\PassOptionsToPackage{dvipsnames}{xcolor}
\documentclass[11pt,letterpaper]{amsart}
\usepackage[T1]{fontenc}
\usepackage[utf8]{inputenc}
\usepackage[margin=1in]{geometry}
\usepackage{amsmath,amsthm,amssymb,mathtools}
\usepackage{newtxtext,newtxmath}
\usepackage{microtype}
\usepackage{enumitem}
\usepackage{needspace}
\usepackage{xcolor}
\usepackage{hyperref}
\hypersetup{colorlinks=true,linkcolor=MidnightBlue,citecolor=Orange,
  urlcolor=MidnightBlue,pdftitle={Shadows and Lang maps for function fields in several variables},
  pdfsubject={Multivariable shadow theorem and maximal abelian extensions}}
\numberwithin{equation}{section}
\newtheorem{theorem}{Theorem}[section]
\newtheorem{lemma}[theorem]{Lemma}
\newtheorem{proposition}[theorem]{Proposition}
\newtheorem{corollary}[theorem]{Corollary}
\theoremstyle{definition}
\newtheorem{definition}[theorem]{Definition}
\newtheorem{example}[theorem]{Example}
\theoremstyle{remark}
\newtheorem{remark}[theorem]{Remark}
\DeclareMathOperator{\Gal}{Gal}

\DeclareMathOperator{\Spec}{Spec}
\DeclareMathOperator{\Fr}{Fr}
\DeclareMathOperator{\Tr}{Tr}
\newcommand{\cD}{\mathcal D}
\newcommand{\cU}{\mathcal U}
\newcommand{\LL}{\mathscr L}
\newcommand{\kk}{\mathbb F}
\newcommand{\ttuple}{\mathbf t}
\newcommand{\alg}{\mathrm{alg}}
\newcommand{\sep}{\mathrm{sep}}
\newcommand{\ab}{\mathrm{ab}}
\newcommand{\up}[1]{\left(\prod_{s\in S}#1\right)\!\big/\cD}
\setlist[enumerate]{label=\textup{(\roman*)},leftmargin=2em,itemsep=3pt}
\allowdisplaybreaks[1]

\title{An analogue of the Kronecker--Weber theorem for function fields in several variables}
\author{Dong Quan Ngoc Nguyen}
\address{Department of Mathematics, University of Maryland, College Park, MD, USA}
\email{dongquan.ngoc.nguyen@gmail.com, dongquan@umd.edu}

\begin{document}
\begin{abstract}
We extend Nguyen's shadow theorem from rational function fields in one
variable to \(F=K(t_1,\ldots,t_d)\), where \(d\) is fixed and \(K\) is an
ultraproduct of fields \(k_s\). Using total-degree bounds and Gauss's
lemma, we show that each finite separable extension of \(F\) has shadows
over \(k_s(t_1,\ldots,t_d)\) of the same degree for almost all \(s\).
In the Galois case the shadows have the same Galois group. The original
extension is recovered as the algebraic part of the ultraproduct of its
shadows. It follows that the maximal abelian extension of \(F\) is the
algebraic part of the ultraproduct of the component maximal abelian
extensions. For any field containing a finite field, we use the normal
basis theorem to realize every cyclic extension of degree \(n\) by a
Lang equation on the unit group of the group algebra of a cyclic group
of order \(n\). The solution fields generate the maximal abelian
extension and give a componentwise description when the \(k_s\) are
finite, including when \(K\) has characteristic zero. We also extend
the shadow and transfer theorems to finitely generated, separably
generated function fields. For such fields over arbitrary pseudofinite
constants, an elementary embedding into an ultraproduct of finite fields
gives shadows and a componentwise Lang description of the maximal
abelian extension in both positive and zero characteristic.
\end{abstract}
\maketitle
\begingroup
\color{Orange}
\hypersetup{linkcolor=Orange}
\tableofcontents
\endgroup

\section{Introduction}

The classical Kronecker--Weber theorem describes the maximal abelian extension of
\(\mathbb Q\) by adjoining roots of unity. For a rational function field
in one variable over a finite field, the Carlitz--Hayes construction
provides an analogue of the Kronecker--Weber theorem in the function field setting, using constant field extensions, Carlitz torsion
fields, and extensions associated with the infinite place. When \(K\)
is a nonprincipal ultraproduct of finite fields \(k_s\), Nguyen applies
this description to the component fields \(k_s(t)\) and recovers the
maximal abelian extension of \(K(t)\) as the algebraic part of the
ultraproduct of their maximal abelian extensions
\cite[Theorems~6.17 and~6.20]{Nguyen}.

In this paper we extend the shadow and maximal abelian transfer theorems
to rational function fields in any fixed finite number \(d\geq1\) of
variables. Let \(\cD\) be a nonprincipal ultrafilter on an infinite
index set \(S\), and set
\begin{gather*}
 K=\up{k_s},\\
 F=K(t_1,\ldots,t_d),\\
 F_s=k_s(t_1,\ldots,t_d).
\end{gather*}
For any field \(M\), write \(M^{\sep}\) for a fixed separable closure of
\(M\). When an algebraic closure of \(M\) has been chosen, we take
\(M^{\sep}\) to be the subfield of elements separable over \(M\).

For arbitrary component fields \(k_s\), Theorem~\ref{thm:shadows} associates
to each finite separable extension \(H/F\) separable shadows \(H_s/F_s\)
of the same degree for almost all \(s\). Their ultraproduct has algebraic
part \(H\) over \(F\). If \(H/F\) is Galois, the shadows are also Galois
with the same Galois group for almost all \(s\). We deduce in
Theorem~\ref{thm:abtransfer} that
\[
 F^{\ab}=\left(\up{F_s^{\ab}}\right)\cap\overline F.
\]
For \(d=1\), these assertions recover Nguyen's results on shadows and
maximal abelian transfer
\cite[Proposition~4.18, Theorem~4.19, and Corollary~4.26]{Nguyen}.

We describe the component fields using Lang equations on the unit groups
of cyclic group algebras. Let \(M\) be a field containing \(\kk_q\), and
let \(C_n\) be a cyclic group of order \(n\). For
\(a\in(M[C_n])^\times\), the equation
\[
 \Phi_q(x)=ax
\]
is taken in \((M^{\sep}[C_n])^\times\), where \(\Phi_q\) raises the
coefficients to their \(q\)-th powers. By Proposition~\ref{prop:langabelian},
the coordinates of a solution generate a finite abelian extension of \(M\).
Theorem~\ref{thm:langgeneration} uses the normal basis theorem to show that
every cyclic extension of degree \(n\) is obtained in this way using
\(C_n\). Thus \(M^{\ab}=\LL_q(M)\), where \(\LL_q(M)\) is the compositum of
the fields obtained as \(n\) and \(a\) vary. The group-algebra method goes
back to Serre \cite[Chap.~VI, \S8]{Serre} and is recalled by Suwa
\cite[p.~495 and Example~2.8]{Suwa}.

For finite component fields \(k_s=\kk_{q_s}\), Theorem~\ref{thm:combined}
then gives the explicit description
\[
 F^{\ab}=\left(\up{\LL_{q_s}(F_s)}\right)\cap\overline F,
\]
which also holds when the ultraproduct \(K\) has characteristic zero.
More precisely, if \(H/F\) is cyclic of degree \(n\), then for almost all
\(s\) its shadow \(H_s\) is generated by the coordinates of a solution of
a single Lang equation over \(F_s[C_n]\). Taking the algebraic part of the
ultraproduct of these fields recovers \(H\).
In one variable the Lang equations give another family of generators for
the same maximal abelian extension described by Nguyen.

Our use of Lang's paper is through the general group construction in
\cite[\S7, pp.~310--311]{Lang}. His Albanese class field theorem
\cite[\S9, Theorem~5, p.~315]{Lang} concerns extensions of Albanese type.
The normal basis argument here gives a field-generation theorem that
includes ramified extensions, as illustrated in
Example~\ref{ex:diagonal}.

The paper is structured as follows. Section~\ref{sec:setup} introduces the ultraproduct notation and
characterizes polynomial and rational function classes with representatives
of uniformly bounded total degree. Section~\ref{sec:irreducibility}
uses total-degree bounds and Gauss's lemma to transfer irreducibility
between \(F\), the component fields \(F_s\), and their ultraproduct
\(\cU(F)\). Section~\ref{sec:transfer} proves the multivariable shadow
theorem and derives the maximal abelian transfer identity.

Section~\ref{sec:lang} develops the Lang equations and combines their
generation theorem with the transfer identity. Theorem~\ref{thm:general}
extends the shadow and abelian transfer theorems to finitely generated,
separably generated function fields over \(K\).
In Section~\ref{sec:pseudofinite}, we extend the maximal abelian transfer identity to rational function fields over arbitrary pseudofinite constant fields. Corollary~\ref{cor:pseudofinite-lang} uses an elementary embedding into
an ultraproduct of finite fields to provide a componentwise description in
both characteristic zero and $p>0$.
Theorem~\ref{thm:pseudofinite-general} combines this argument with
Theorem~\ref{thm:general} to extend the shadow theorem and the
componentwise description of maximal abelian extensions to finitely
generated, separably generated function fields over pseudofinite
constant fields.

\section{Ultraproducts and bounded-degree representatives}
\label{sec:setup}

Let \(S\) be an infinite set and \(\cD\) a nonprincipal ultrafilter on \(S\). If \(X_s\) is a set and \(a_s\in X_s\) for every \(s\in S\), we write
\([a_s]\) for the element of the ultraproduct \(\up{X_s}\) of the $X_s$ with respect to $\cD$ represented by the family
\((a_s)_{s\in S}\). Two families represent the same element precisely when
\(\{s\in S:a_s=b_s\}\in\cD\). The phrase ``almost all'' means ``on a set belonging to \(\cD\).'' For notation and some brief background on ultraproducts, see Nguyen \cite{Nguyen}.

Let \((k_s)_{s\in S}\) be a family of fields.
Let \(K\) be the ultraproduct of the fields \(k_s\) with respect to \(\cD\).

Fix a positive integer \(d\), independent of \(s\), and let
\(\ttuple=(t_1,\ldots,t_d)\) be a tuple of indeterminates.
Let \(A\) be the polynomial ring over \(K\) in these indeterminates.
Let \(F\) be the fraction field of \(A\).

For each \(s\in S\), let \(A_s\) be the polynomial ring over \(k_s\)
in the same indeterminates.
Let \(F_s\) be the fraction field of \(A_s\).

Let \(\cU(A)\) be the ultraproduct of the rings \(A_s\) with respect to \(\cD\).
Let \(\cU(F)\) be the ultraproduct of the fields \(F_s\) with respect to \(\cD\).
We summarize the notation in the following.
\begin{equation}\label{eq:setup}
\begin{gathered}
 K=\up{k_s},\\
 \ttuple=(t_1,\ldots,t_d),\\
 d\geq1,\\
 A=K[\ttuple],\\
 F=K(\ttuple),\\
 A_s=k_s[\ttuple],\\
 F_s=k_s(\ttuple),\\
 \cU(A)=\up{A_s},\\
 \cU(F)=\up{F_s}.
\end{gathered}
\end{equation}
Coefficientwise evaluation gives natural embeddings
\(A\hookrightarrow\cU(A)\) and \(F\hookrightarrow\cU(F)\).

For a polynomial \(P\in A\), write
\begin{gather*}
 P=\sum_{\alpha\in I} c_\alpha\ttuple^\alpha,\\
 I\subseteq\mathbb Z_{\geq 0}^d\text{ finite},\\
 \ttuple^\alpha=t_1^{\alpha_1}\cdots t_d^{\alpha_d}.
\end{gather*}
For each \(\alpha\in I\), choose \(c_{\alpha,s}\in k_s\) such that
\(c_\alpha=[c_{\alpha,s}]\), and set
\[
 P_s=\sum_{\alpha\in I} c_{\alpha,s}\ttuple^\alpha\in A_s.
\]
Then \((P_s)_{s\in S}\) is a family of \emph{coefficientwise representatives}
of \(P\), that is, $P = [P_s]$. For a rational function \(f=P/Q\in F\), with \(P,Q\in A\)
and \(Q\ne0\), choose polynomial representatives \(P_s\) and \(Q_s\)
as above. At least one coefficient of \(Q\) is nonzero, so
\(\{s\in S:Q_s\ne0\}\in\cD\). Define
\[
 f_s=\begin{cases}
 P_s/Q_s, & Q_s\ne0,\\
 0, & Q_s=0.
 \end{cases}
\]
The family \((f_s)_{s\in S}\) consists of \emph{coefficientwise representatives}
of \(f\), that is, $f = [f_s]$. Any two such choices
agree almost everywhere. The same convention is used for finite tuples
of rational functions and polynomials over \(F\).

\begin{lemma}
\label{lem:bounded}
\begin{itemize}
\item []
\item[(i)] The image of \(A\) in \(\cU(A)\) consists precisely of classes admitting
polynomial representatives of uniformly bounded total degree almost
everywhere.

\item[(ii)] The image of \(F\) in \(\cU(F)\) consists precisely of classes
admitting rational-function representatives with uniformly bounded total
degrees of numerator and denominator almost everywhere.
\end{itemize}
\end{lemma}
\begin{proof}
Let \(\iota_A\colon A\hookrightarrow\cU(A)\) and
\(\iota_F\colon F\hookrightarrow\cU(F)\) be the natural embeddings.

\textup{(i)} Suppose \([P_s]\in\cU(A)\) satisfies
\(B=\{s\in S:\deg P_s\le N\}\in\cD\) for some \(N\ge0\).
Set \(I_N=\{\alpha = (\alpha_1, \ldots, \alpha_d) \in\mathbb Z_{\ge0}^d:|\alpha|\le N\}\), where
\(|\alpha|=\alpha_1+\cdots+\alpha_d\). For \(s\in B\), one can write
\(P_s=\sum_{\alpha\in I_N}c_{\alpha,s}\ttuple^\alpha\) for some $c_{\alpha,s} \in k_s$. For each  \(s\notin B\), set
\(c_{\alpha,s}=0\) for all $\alpha \in I_N$. Then
\[
 P=\sum_{\alpha\in I_N}[c_{\alpha,s}]\ttuple^\alpha\in A,
\]
and 
\[
 \iota_A(P)=[P_s].
\]
Conversely, for any \(P\in A\), choose \(N\ge0\) so its monomials lie in
\(I_N\). Its coefficientwise representatives \(P_s\) satisfy
\(\deg P_s\le N\) for all \(s\in S\).

\textup{(ii)} Suppose \([f_s]\in\cU(F)\) has representatives
\(f_s=P_s/Q_s\) with \(P_s,Q_s\in A_s\), \(Q_s\ne0\), and
\[
 B=\{s\in S:\max(\deg P_s,\deg Q_s)\le N\}\in\cD
\]
for some \(N\ge0\). By (i), there are \(P,Q\in A\) with
\(\iota_A(P)=[P_s]\) and \(\iota_A(Q)=[Q_s]\). Since
\(\{s\in S:Q_s\ne0\}=S\in\cD\), we have \([Q_s]\ne0\) and hence \(Q\ne0\).
Therefore
\[
 \iota_F(P/Q)=[P_s]/[Q_s]=[P_s/Q_s]=[f_s].
\]
Conversely, let \(f=P/Q\in F\) with \(P,Q\in A\) and \(Q\ne0\).
Choose \(N\ge0\) such that the total degrees of \(P\) and \(Q\) are less than $N$.
Their coefficientwise representatives \(P_s,Q_s\) have total degrees
bounded above by \(N\), and \(\{s\in S:Q_s\ne0\}\in\cD\).
Thus \(\iota_F(f)\) has representatives of the required form.
\end{proof}

For each $s \in S$, choose an algebraic closure \(\overline{F_s}\) of $F_s$, and set
\begin{equation}\label{eq:ambient}
\begin{gathered}
 \Omega=\up{\overline{F_s}},\\
 \overline F=\{x\in\Omega:x\text{ is algebraic over }F\}.
\end{gathered}
\end{equation}
By \L o\'s's theorem, we know that \(\Omega\) is algebraically closed. Its relative
algebraic closure \(\overline F\) is an algebraic closure of \(F\) (see \cite{LangAlgebra}).

If \(L_s\) is an intermediate field of \(\overline{F_s}/F_s\), write
\[
 L=\up{L_s},
\]
and set
\[
L_{\alg}=L\cap\overline F.
\]

Following Nguyen \cite{Nguyen}, we call $L_{\alg}$ the \emph{algebraic part} of \(L\) over \(F\).

\section{Irreducibility in the multivariable ultra-hull}
\label{sec:irreducibility}

In this section, we extend some irreducibility results in Nguyen \cite{Nguyen} to function fields in several variables.

\begin{lemma}
\label{lem:polyirr}

Let \(Q\in K[X_1,\ldots,X_r]\) be a nonconstant polynomial, with
coefficientwise representatives \(Q_s \in k_s[X_1, \ldots, X_r]\), that is, $Q = [Q_s]$. Then \(Q\) is irreducible over $K$ if and
only if \(Q_s\) is irreducible over $k_s$ for almost all \(s\).
\end{lemma}
\begin{proof}

Suppose that \(Q=BC\) for some nonconstant polynomials \(B,C\in K[X_1,\ldots,X_r]\).
Choose coefficientwise representatives \(B_s,C_s \in k_s[X_1, \ldots, X_r]\) of $B, C$, respectively. Write
\(q_\alpha,b_\beta,c_\gamma\) for the coefficients of \(Q,B,C\),
respectively, and append the index \(s\) for the corresponding
coefficients of their representatives, that is, $q_\alpha = [q_{\alpha, s}]$, $b_\beta = [b_{\beta, s}]$, and $c_{\gamma} = [c_{\gamma, s}]$. Missing coefficients are taken
to be zero. The identity \(Q=BC\) gives
\[
 q_\alpha=\sum_{\beta+\gamma=\alpha}b_\beta c_\gamma,
\]
which implies that
\[
\biggl\{s\in S:q_{\alpha,s}
   =\sum_{\beta+\gamma=\alpha}b_{\beta,s}c_{\gamma,s}\biggr\} \in \cD.
\]

Because the representatives use fixed finite sets of monomials, only
finitely many of these coefficient equalities need to be checked.
Furthermore, choose \(\beta_0,\gamma_0\) of positive total degree such that
\(b_{\beta_0}\ne0\) and \(c_{\gamma_0}\ne0\). Then
\begin{gather*}
 \{s\in S:b_{\beta_0,s}\ne0\}\in\cD,\\
 \{s\in S:c_{\gamma_0,s}\ne0\}\in\cD.
\end{gather*}
On the finite intersection of these sets with the sets of coefficient
equalities, we see that \(Q_s=B_sC_s\) and both factors are nonconstant. Thus
\(Q_s\) is reducible for almost all \(s\).

Conversely, suppose that \(Q_s=B_sC_s\) such that $B_s, C_s$ are nonconstant polynomials for almost all $s$.
For nonzero polynomials over a field,
\[
 \deg_{\mathrm{tot}}(B_sC_s)
 =\deg_{\mathrm{tot}}B_s+\deg_{\mathrm{tot}}C_s,
\]
where $\deg_{\mathrm{tot}}$ denotes the total degree of a polynomial in $k_s[X_1, \ldots, X_r]$. Hence the total degrees of both factors $B_s, C_s$ are bounded by a fixed integer. Their coefficient ultraproducts give polynomials \(B,C\) in \(K[X_1, \ldots, X_r]\) such that
\(Q=BC\). Since \(B_s,C_s\) are nonconstant for almost all \(s\) and
have uniformly bounded total degrees, there is a fixed monomial of positive
degree whose coefficient in \(B_s\) is nonzero for almost all \(s\), and
similarly for \(C_s\). Thus \(B\) and \(C\) are nonconstant, which proves
the converse.
\end{proof}

We prove the main result in this section.

\begin{theorem}
\label{thm:irreducibility}

Let \(f(Z)\) be a nonconstant polynomial in $F[Z]$, and let $f_s(Z)\in F_s[Z]$ be its coefficientwise
representatives. Then the following are equivalent.

\begin{enumerate}

\item \(f\) is irreducible over \(F\);

\item \(f_s\) is irreducible over \(F_s\) for almost all \(s\);

\item \(f\) is irreducible over \(\cU(F)\).

\end{enumerate}

\end{theorem}

\begin{proof}

Suppose first that \(f\) is irreducible over \(F\). Clearing denominators
and dividing by the gcd of the resulting coefficients, we obtain a primitive
polynomial \(P\in A[Z]\). Since \(A\) is a UFD, Gauss's lemma (see Lang \cite{LangAlgebra}) implies that
\(P\) is irreducible in \(K[t_1,\ldots,t_d,Z]\). By
Lemma~\ref{lem:polyirr}, its coefficientwise representatives \(P_s\) are irreducible in
\(k_s[t_1,\ldots,t_d,Z]\) for almost all $s$. Note that their positive \(Z\)-degree
is preserved. Another application of Gauss's lemma using similar arguments shows that the representatives $P_s$ are irreducible over \(F_s\). The nonzero scalar relating \(P\) and \(f\) also transfers, and thus \(f_s\) is irreducible over \(F_s\) for almost all $s$.

For a fixed positive degree in \(Z\), irreducibility is a first-order
condition in the language of fields (see \cite[\S4.4]{Chatzidakis}).
Indeed, one can exclude factorizations of every pair
of positive degrees adding to that degree. \L o\'s's theorem \cite{BellSlomson} therefore
gives the equivalence of (ii) and (iii). Finally part (iii) implies part (i) since
\(F\subseteq\cU(F)\).
\end{proof}

\begin{remark}

In \cite[Lemma~4.5]{Nguyen}, the author proves a version of the above theorem for function fields in one variable. The theorem above is a generalization of \cite[Lemma~4.5]{Nguyen} to the multivariable case. 

\end{remark}

\begin{corollary}\label{cor:disjoint}

The field \(F\) is relatively algebraically closed in \(\cU(F)\). For every
finite separable extension \(H/F\) in \(\overline F\), the multiplication
map identifies
\begin{equation}
\label{eq:disjoint}
\begin{gathered}
 \cU(F)\otimes_F H\simeq\cU(F)H,\\
 [\cU(F)H:\cU(F)]=[H:F].
\end{gathered}
\end{equation}
In particular, \(H\) and \(\cU(F)\) are linearly disjoint over \(F\).

\end{corollary}

\begin{proof}

By Theorem~\ref{thm:irreducibility}, a minimal polynomial of an element $\alpha$ of \(\cU(F)\) that is algebraic over \(F\)
remains irreducible over \(\cU(F)\), but has a root $\alpha$ there. Thus its degree equals one, and hence $\alpha$ belongs to $F$. Therefore \(F\) is relatively algebraically closed in \(\cU(F)\).

For the second assertion, choose a primitive element of
\(H/F\) and apply Theorem~\ref{thm:irreducibility} to its minimal
polynomial.

\end{proof}

\section{The maximal abelian extension of \texorpdfstring{\(F\)}{F}}
\label{sec:transfer}

In this section, we provide a description of the maximal abelian extension of $F$ based on the maximal abelian extensions of the $F_s$. 

\subsection{The multivariable shadow theorem}

We begin by proving a separability result about the algebraic part of the ultraproduct of the separable extensions $L_s/F_s$. 

\begin{lemma}[Separable and Galois algebraic parts]\label{lem:algpart}

Suppose that \(L_s/F_s\) is separable algebraic for almost all \(s\). Then
\(L_{\alg}/F\) is separable. If \(L_s/F_s\) is Galois for almost all
\(s\), then \(L_{\alg}/F\) is Galois.
\end{lemma}
\begin{proof}
Take \(\alpha=[\alpha_s]\in L_{\alg}\), with \(\alpha_s\in L_s\),
and let \(f\in F[Z]\) be its monic minimal polynomial. Since \(f(\alpha)=0\), $f_s(\alpha_s) = 0$ for almost all $s$. 

By Theorem~\ref{thm:irreducibility}, and since $f$ is the monic minimal polynomial of $\alpha$, \(f_s\) is the monic minimal polynomial of \(\alpha_s\) for almost all $s$.
If \(\operatorname{char}F=0\), then \(f\) is separable. If
\(\operatorname{char}F=p>0\), then the characteristic of $F_s$ equals \(p\)
for almost all $s$. An equality \(\dfrac{df}{dZ} =0\) then implies that
\(\dfrac{df_s}{dZ}=0\), contradicting separability of \(L_s/F_s\). Hence \(f\)
is separable in either case.

In the Galois case, we see that \(f_s\) splits in \(L_s\) for almost all $s$.
Splitting of a polynomial of fixed degree into linear factors naturally transfers to the ultraproduct, and thus
 \(f\) splits in \(L\). Every one of its roots is algebraic over \(F\)
and thus lies in \(L_{\alg}\), which proves normality of $L_{\alg}$. 

\end{proof}

\begin{theorem}[Multivariable shadow theorem]\label{thm:shadows}

We maintain the notation as in Section~\ref{sec:setup}. Let \(H/F\) be a finite separable
extension of degree \(m\), inside \(\overline F\). Choose a primitive
element \(\alpha\) such that $H = F(\alpha)$. Write \(\alpha=[\alpha_s]\) in
\(\Omega\), where the $\alpha_s$ are in $\overline F_s$. Set \(H_s=F_s(\alpha_s)\). Then

\begin{enumerate}

\item [(i)] For almost all \(s\), the extension \(H_s/F_s\) is separable of
degree \(m\).

\item [(ii)]
\begin{equation}\label{eq:shadowfield}
\begin{gathered}
 \cU(H):=\up{H_s}=\cU(F)H,\\
 \cU(H)_{\alg} = \cU(H)\cap\overline F=H.
\end{gathered}
\end{equation}

\item [(iii)] If \(H\) is a Galois extension over $F$ with Galois group \(G = \Gal(H/F)\), then the extension \(H_s/F_s\) is
Galois with Galois group isomorphic to \(G\) for almost all \(s\). Moreover,
restriction gives a canonical isomorphism
\begin{equation}\label{eq:shadowgroup}
 \Gal(\cU(F)H/\cU(F))\xrightarrow{\ \sim\ }\Gal(H/F).
\end{equation}
For almost all \(s\), there are isomorphisms
\(\phi_s\colon G\xrightarrow{\sim}\Gal(H_s/F_s)\) such that the lift of
\(g\in G\) under \eqref{eq:shadowgroup} acts on \(\cU(F)H=\cU(H)\) by
\([x_s]\mapsto[\phi_s(g)(x_s)]\). Furthermore, the map \(g\mapsto[\phi_s(g)]\)
identifies \(G\) with \(\prod_s\Gal(H_s/F_s)/\cD\).

\item [(iv)]If \(H\subseteq L_{\alg}\), where
\(L=\prod_sL_s/\cD\subseteq\Omega\), then $H_s$ can be chosen such that
\(H_s\subseteq L_s\) for almost all $s$.

\end{enumerate}

\end{theorem}

\begin{remark}
\label{rem:shadows}

Following Nguyen's terminology for function fields in one variable
\cite{Nguyen}, we call \(H_s\) the \emph{\(s\)-th shadow of \(H\)}.
Theorem~\ref{thm:shadows} extends this construction to function fields
in several variables.

\end{remark}

\begin{proof}

Let \(f\in F[Z]\) be the monic minimal polynomial of \(\alpha\),
of degree \(m\). Its coefficientwise representatives \(f_s\) satisfy
\(f_s(\alpha_s)=0\) for almost all $s$, and by
Theorem~\ref{thm:irreducibility} the polynomial $f_s$ is irreducible for almost all $s$. Furthermore, $f_s$ is of degree $m$ for almost all $s$.

Since $H/F$ is a separable extension, the discriminant of $f$ is nonzero. Since $f = [f_s]$, it follows that the discriminant of $f$ is the ultraproduct of the discriminants of the $f_s$ with respect to $\cD$, which implies that the discriminant of $f_s$ is nonzero for almost all $s$. Therefore $H_s/F_s$ is separable of degree $m$ for almost all $s$, which proves (i).

By (i), every \([x_s]\in\up{H_s}\) has a coefficient expansion
\(x_s=\sum_{i=0}^{m-1}b_{i,s}\alpha_s^i\) with \(b_{i,s}\in F_s\) for
almost all \(s\). Choosing the coefficients arbitrarily at the remaining
indices gives
\[
 [x_s]=\sum_{i=0}^{m-1}[b_{i,s}]\alpha^i\in\cU(F)(\alpha).
\]
Conversely, \(\up{H_s}\) contains both \(\cU(F)\) and \(\alpha\), so it
contains \(\cU(F)(\alpha)\). Since \(H=F(\alpha)\) and
\(F\subseteq\cU(F)\), we obtain
\[
 \cU(H) = \up{H_s}=\cU(F)(\alpha)=\cU(F)H.
\]
For the algebraic-part assertion, take \(\beta\in \cU(H)_{\alg} = \cU(H)\cap\overline F\).
By Lemma~\ref{lem:algpart}, \(\beta\) is separable over \(F\).
Thus \(E=H(\beta)\) is finite separable over \(F\), and
Corollary~\ref{cor:disjoint} implies that
\[
 [E:F]=[\cU(F)E:\cU(F)]\leq[\cU(F)H:\cU(F)]=m.
\]
As \(H\subseteq E\) and \([H:F]=m\), we obtain \(E=H\), which proves
(ii).

Suppose now that \(H\) is a Galois extension over $F$. For each \(\sigma\in G = \Gal(H/F)\), choose
the unique polynomial \(r_\sigma(Z)\in F[Z]\) of degree less than
\(m\) such that
\[
 \sigma(\alpha)=r_\sigma(\alpha).
\]
Since \(\sigma\) fixes \(F\), we have
\(f(r_\sigma(\alpha))=\sigma(f(\alpha))=0\). Also,
\(r_\sigma(\alpha)\ne r_\tau(\alpha)\) for \(\sigma\ne\tau\) since
an \(F\)-automorphism of \(H=F(\alpha)\) is uniquely determined by the image of
\(\alpha\). We see that
\[
 r_{\sigma\tau}(\alpha)
 =\sigma\bigl(r_\tau(\alpha)\bigr)
 =r_\tau\bigl(\sigma(\alpha)\bigr)
 =r_\tau\bigl(r_\sigma(\alpha)\bigr),
\]
where the second equality holds because \(\sigma\) fixes the coefficients
of \(r_\tau\).

Write \(r_{\sigma,s} \in F_s[Z]\) for the coefficientwise representatives of
\(r_\sigma\), that is, $r_\sigma = [r_{\sigma, s}]$. Each of the preceding equalities and inequalities holds for
the representatives on a set in \(\cD\). Since \(G\) is finite, their
intersection with the set on which \(f_s\) is the minimal polynomial of
\(\alpha_s\) also belongs to \(\cD\).

For every \(s\) in this intersection, \(r_{\sigma,s}(\alpha_s)\) is a
root of \(f_s\) in \(H_s\). Thus the substitution
\(\sigma_s(\alpha_s)=r_{\sigma,s}(\alpha_s)\) defines an
\(F_s\)-embedding \(H_s\to H_s\), which is an automorphism because
\([H_s:F_s]=m\). The transferred inequalities give \(m\) distinct
automorphisms. The transferred composition identity gives
\[
 (\sigma_s\circ\tau_s)(\alpha_s)
 =r_{\tau,s}\bigl(r_{\sigma,s}(\alpha_s)\bigr)
 =r_{\sigma\tau,s}(\alpha_s)
 =(\sigma\tau)_s(\alpha_s).
\]
Since \(\alpha_s\) generates \(H_s/F_s\), the map
\(\sigma\mapsto\sigma_s\) preserves composition. The \(m\) distinct
automorphisms account for the full degree, and thus \(H_s/F_s\) is Galois. Therefore
the map \(\sigma\mapsto\sigma_s\) is an isomorphism for almost all \(s\).

Under \eqref{eq:disjoint}, the map
\(u\otimes h\mapsto u\otimes\sigma(h)\) gives the unique extension of
\(\sigma\in G\) to \(\cU(F)H\) fixing \(\cU(F)\), since
\(\cU(F)\) and \(H\) generate the compositum. Conversely, any
\(\rho\in\Gal(\cU(F)H/\cU(F))\) sends each \(h\in H\) to a root
of its minimal polynomial over \(F\). All such roots lie in \(H\)
by normality. Applying the same argument to \(\rho^{-1}\) gives
\(\rho(H)=H\). Extension and restriction are inverse, which proves
\eqref{eq:shadowgroup}.

The componentwise action fixes \(\cU(F)\) and satisfies
\[
 [\sigma_s(\alpha_s)]=[r_{\sigma,s}(\alpha_s)]
 =r_\sigma(\alpha)=\sigma(\alpha).
\]
It therefore agrees with the extension of \(\sigma\) on
\(\cU(F)H=\cU(F)(\alpha)\). Under the isomorphisms
\(\sigma\mapsto\sigma_s\) for almost all \(s\), any family of component
automorphisms corresponds to a family \((g_s)\) in \(G\). Since \(G\)
is finite, exactly one set \(\{s:g_s=g\}\), with \(g\in G\), belongs
to \(\cD\). Thus each class comes from a unique \(g\in G\), proving the
last assertion of (iii).

For (iv), choose the representatives \(\alpha_s\) inside \(L_s\),
which is possible because \(\alpha\in L\). The preceding arguments apply
unchanged, and \(F_s(\alpha_s)\subseteq L_s\).

\end{proof}

\subsection{Maximal abelian extension transfer}

\begin{proposition}\label{prop:abelianpart}
If \(L_s/F_s\) is abelian for almost all \(s\), then \(L_{\alg}/F\)
is abelian.
\end{proposition}
\begin{proof}
By Lemma~\ref{lem:algpart}, \(L_{\alg}/F\) is Galois. By Theorem \ref{thm:shadows}, every finite
Galois subextension \(H/F\) has Galois shadows \(H_s/F_s\) inside
\(L_s\), with the same finite Galois group. Since $\Gal(H_s/F_s)$ is abelian for almost all $s$, $\Gal(H/F)$ is abelian.
Taking the inverse limit of these finite groups $\Gal(H/F)$ proves the assertion.
\end{proof}

\begin{theorem}[Maximal abelian extension transfer]\label{thm:abtransfer}

For arbitrary component constant fields \(k_s\) and fixed finite \(d\),
\begin{equation}\label{eq:abtransfer}
 \boxed{\displaystyle
 F^{\ab}=\left(\up{F_s^{\ab}}\right)\cap\overline F.}
\end{equation}
\end{theorem}
\begin{proof}
The right-hand side is abelian over \(F\) by
Proposition~\ref{prop:abelianpart}, hence is contained in \(F^{\ab}\).
Conversely, take any finite abelian extension \(H/F\) in \(\overline F\).
Theorem~\ref{thm:shadows} provides abelian shadows \(H_s/F_s\)
with \(H_s\subseteq F_s^{\ab}\) for almost all $s$. Their ultraproduct $\up{H_s}$
contains \(H\), so \(H\) is contained in the right-hand side of
\eqref{eq:abtransfer}. Taking the union over all finite abelian \(H/F\), we deduce that $F^{\ab}$ is contained in $\left(\up{F_s^{\ab}}\right)\cap\overline F$.

\end{proof}

\begin{remark}
Equation~\eqref{eq:abtransfer} generalizes the transfer assertion of
\cite[Corollary~4.26]{Nguyen}. It becomes a generation theorem in terms
of specified equations only after the component fields \(F_s^{\ab}\)
have been described. Section~\ref{sec:lang}
supplies such a description when the component constants are finite.
\end{remark}

\section{Lang maps and maximal abelian extensions over ultra-finite fields}\label{sec:lang}

\subsection{Lang maps on cyclic group algebras}
\label{subsec:langmaps}

Fix \(k=\kk_q\). We use the following form of Lang's group construction
\cite[\S7]{Lang} (see also Milne \cite[Theorem~17.96]{Milne}).

\begin{theorem}[Lang's map]\label{thm:lang}
Let \(T/k\) be a smooth connected commutative algebraic group. Denote by
\(\Fr_q\colon T\to T\) the \(q\)-power Frobenius endomorphism over
\(k=\kk_q\). On each affine open subscheme \(V=\Spec A\subseteq T\), its
pullback on \(A\) sends \(h\) to \(h^q\), and thus on geometric points it
raises the affine coordinates to their \(q\)-th powers. Then the map
\begin{gather*}
 \lambda_T:T\longrightarrow T,\\
 x\longmapsto\Fr_q(x)x^{-1}
\end{gather*}
in multiplicative notation is a finite \'etale surjective homomorphism whose kernel is the constant group scheme associated with \(T(k)\).

\end{theorem}
\begin{proof}

By Milne \cite[Theorem~17.96 and Corollary~17.97]{Milne}, the map
\(x\mapsto x\Fr_q(x^{-1})\) is surjective. Its value at \(x\) is
\(\lambda_T(x)^{-1}\), so composing it with inversion shows that
\(\lambda_T\) is surjective. Since \(\Fr_q\) is a group endomorphism
and \(T\) is commutative, we have
\[
 \lambda_T(xy)=\Fr_q(x)\Fr_q(y)y^{-1}x^{-1}
 =\lambda_T(x)\lambda_T(y).
\]

Let \(e\) be the identity of \(T\), and write \(\operatorname{Lie}(T)\)
for the tangent space of \(T\) at \(e\). For a morphism \(f\), let
\((df)_x\) denote its differential at \(x\), the induced linear map
from the tangent space at \(x\) to the tangent space at \(f(x)\).
Write \(\mu(x,y)=xy\) for multiplication and \(\iota(x)=x^{-1}\) for inversion.
For a local function \(h\), its pullback is \(\Fr_q^*h=h\circ\Fr_q\), so
\[
 d(\Fr_q^*h)=d(h^q)=q h^{q-1}\,dh=0,
\]
so \((d\Fr_q)_e=0\). For \(v,w\in \operatorname{Lie}(T)\), we have
\begin{gather*}
 d\mu_{(e,e)}(v,w)=v+w,\\
 d\iota_e(v)=-v.
\end{gather*}
Thus \(\lambda_T=\mu\circ(\Fr_q,\iota)\) gives
\[
 (d\lambda_T)_e(v)
 =d\mu_{(e,e)}\bigl((d\Fr_q)_e(v),d\iota_e(v)\bigr)
 =d\mu_{(e,e)}(0,-v)=-v.
\]
For a geometric point \(x\), write \(L_x(y)=xy\) for left translation.
Since \(\lambda_T\) is a homomorphism, we see
\[
 (\lambda_T\circ L_x)(y)=\lambda_T(xy)
 =\lambda_T(x)\lambda_T(y)
 =(L_{\lambda_T(x)}\circ\lambda_T)(y).
\]

Using \(L_x(e)=x\) and \(\lambda_T(e)=e\), the chain rule gives
\[
 (d\lambda_T)_x\circ(dL_x)_e
 =(dL_{\lambda_T(x)})_e\circ(d\lambda_T)_e.
\]
Both translation differentials are isomorphisms, and
\((d\lambda_T)_e=-\mathrm{id}\) on \(\operatorname{Lie}(T)\). Thus
\((d\lambda_T)_x\) is an isomorphism at every geometric point \(x\).
The source and target are both the smooth group \(T\), so the Jacobian
criterion for morphisms between smooth varieties of the same dimension
implies that \(\lambda_T\) is \'etale.

We now prove that $\lambda_T$ is a finite homomorphism. Let \(N=\ker\lambda_T\). For \(x\in T(\overline k)\), we see that the equation
\[
 \lambda_T(x)=1
\]
is equivalent to $\Fr_q(x)=x$. Since the elements of \(\overline k\) fixed by the \(q\)-power map
are exactly those of \(k\), the last equation is equivalent to $x\in T(k)$. 

The fiber \(N\) is \'etale of finite type
over \(k\), and all its geometric points are \(k\)-rational. Hence
\(N\) is the finite constant group scheme associated with \(T(k)\).

Write \(P=T\times_{\lambda_T,T,\lambda_T}T\) for the fiber product
of the two copies of \(T\) over the target of \(\lambda_T\). The fiber product is equipped with
projections \(p_1,p_2\colon P\to T\) satisfying
\(\lambda_T\circ p_1=\lambda_T\circ p_2\). For any \(k\)-scheme \(S\)
and morphisms \(a,b\colon S\to T\) with
\(\lambda_T\circ a=\lambda_T\circ b\), there is a unique morphism
\(S\to P\) whose compositions with \(p_1,p_2\) are \(a,b\), respectively.
In particular, for every \(k\)-algebra \(R\), we have
\[
 P(R)=\{(x,y)\in T(R)\times T(R):\lambda_T(x)=\lambda_T(y)\}.
\]
If \(\lambda_T(x) = \lambda_T(y)\), then
\(x^{-1}y\in N\). In fact, the maps
\((x,n) \in T\times_k N \mapsto(x,xn) \in P \) and \((x,y) \in P \mapsto(x,x^{-1}y) \in T\times_k N\) identify
\(T\times_k N\) with \(P\).
Thus the surjective \'etale map \(\lambda_T\) is an \(N\)-torsor.
To see the local trivialization, use \(\lambda_T\colon T\to T\) itself
as a surjective \'etale cover of the target. Pulling back \(\lambda_T\)
along this cover gives the first projection \(p_1\colon P\to T\), whose
base is the covering copy of \(T\). Under the isomorphism
\((x,n)\mapsto(x,xn)\), this projection becomes \(T\times_k N\to T\).
Since \(N\) is the constant group scheme associated with \(T(k)\),
we have an isomorphism over the covering copy of \(T\)
\[
 T\times_k N\cong\coprod_{n\in T(k)} T.
\]
Each copy maps isomorphically to the base of the pulled-back map.
Over a geometric point \(x\) of the cover, the copy indexed by
\(n\in T(k)\) corresponds to the point \(xn\) in the Lang fiber
over \(\lambda_T(x)\). By \'etale descent, \(\lambda_T\) is finite
\'etale of degree \(\mathrm{card}(T(k))\).
\end{proof}

For \(n\geq1\), let
\begin{align*}
 C_n &= \langle u\mid u^n=1\rangle,\\
 R_n &= k[C_n]=k[u]/(u^n-1).
\end{align*}

Let $T_n$ be the algebraic group defined by
\[
 T_n(B)=(B[u]/(u^n-1))^\times
\]
for any commutative \(k\)-algebra \(B\). For a tuple
\(\boldsymbol{x}=(x_0,\ldots,x_{n-1})\), we write
\begin{equation}\label{eq:det}
 \Delta_n(\boldsymbol{x})
 =\det\bigl(x_{(i-j)\bmod n}\bigr)_{0\leq i,j<n}.
\end{equation}
Note that $\Delta_n$ is the determinant of the matrix associated to the linear map induced by multiplication by
\(x=\sum_i x_i u^i\) in the basis \(1,u,\ldots,u^{n-1}\). Thus one can define $T_n$ as
\[
 T_n=\Spec k[X_0,\ldots,X_{n-1},\Delta_n^{-1}].
\]

$T_n$ is a nonempty open subset of affine \(n\)-space, hence smooth and
geometrically connected, and its group law is commutative.
These assertions do not require \(n\) to be prime to the characteristic.

On points in $T_n(B)$, we define
\begin{equation}\label{eq:coefffrobenius}
 \Phi_q\left(\sum_{i=0}^{n-1}x_i u^i\right)
 =\sum_{i=0}^{n-1}x_i^q u^i.
\end{equation}
For a commutative \(k\)-algebra \(B\), the coordinates of
\(x=\sum_{i=0}^{n-1}x_i u^i\in T_n(B)\) are
\((x_0,\ldots,x_{n-1})\) in the fixed \(B\)-basis
\(1,u,\ldots,u^{n-1}\) of \(B[u]/(u^n-1)\). The Frobenius
\(\Fr_q\) sends this tuple to \((x_0^q,\ldots,x_{n-1}^q)\).
Expressing the resulting tuple in the same basis gives
\eqref{eq:coefffrobenius}. For \(n\geq2\), the element \(u\) has
coordinate tuple \((0,1,0,\ldots,0)\), so \(\Phi_q(u)=u\).
For \(n=1\), we have \(u=1\), which is also fixed by $\Phi_q$.

The ring power of \(x\) is \(x^q=\sum_{i=0}^{n-1}x_i^q u^{iq}\).
For example, when \(n\geq2\) and \(a+bu\) is a unit, the two
operations give
\begin{gather*}
 \Phi_q(a+bu)=a^q+b^q u,\\
 (a+bu)^q=a^q+b^q u^q.
\end{gather*}

For any commutative \(k\)-algebra \(B\) and any \(x\in T_n(B)\),
we call the value
\[
 \lambda_{T_n}(x)=\Phi_q(x)x^{-1}
\]
the \emph{Lang image} of \(x\). Thus \(x\) has Lang image \(a\) if and
only if \(\Phi_q(x)=ax\).

\begin{definition}[Fields generated by Lang equations]
\label{def:langfield}

Let \(M/k\) be any field extension. For
\(a=\sum_j a_j u^j\in(M[C_n])^\times\), choose
\(x=\sum_i x_i u^i\in(M^{\sep}[C_n])^\times\), with $x_i \in M^{\sep}$, satisfying the equation
\begin{equation}
\label{eq:langequation}
 \Phi_q(x)=ax,
\end{equation}
and set 
\[
M_{q,n,a}=M(x_0,\ldots,x_{n-1}).
\] 

The coefficient of \(u^i\) in \(\Phi_q(x)\) is \(x_i^q\). The product
\(ax\) has the expansion
\[
 ax=\sum_{j=0}^{n-1}\sum_{\ell=0}^{n-1}a_jx_\ell u^{j+\ell}.
\]
Since \(u^n=1\), a term contributes to the coefficient of \(u^i\)
exactly when \(j+\ell\equiv i\pmod n\). For each \(j\), the unique
index \(\ell\in\{0,\ldots,n-1\}\) with this property is
\((i-j)\bmod n\). Comparing coefficients, we deduce that the equation \(\Phi_q(x)=ax\) for \(x=\sum_i x_i u^i\in(M^{\sep}[C_n])^\times\)  is equivalent to the following conditions:
\begin{equation}\label{eq:coordinates}
 \left\{\begin{aligned}
 x_i^q&=\sum_{j=0}^{n-1}a_jx_{(i-j)\bmod n}
 &&(0\leq i<n),\\
 \Delta_n(\boldsymbol{x})&\ne0.
 \end{aligned}\right.
\end{equation}
The determinant \(\Delta_n(\boldsymbol{x})\) is that of the
\(M^{\sep}\)-linear map given by multiplication by \(x\) on
\(M^{\sep}[C_n]\). If the determinant is nonzero, this map is
surjective, so some \(y\in M^{\sep}[C_n]\) satisfies \(xy=1\).
Conversely, when \(x\) is a unit, multiplication by \(x^{-1}\)
inverts the map. Thus \(\Delta_n(\boldsymbol{x})\ne0\) is equivalent to
the condition that \(x\) is a unit. Using the same arguments,  \(a=\sum_j a_j u^j\in(M[C_n])^\times\)  is equivalent to the condition \(\Delta_n(\boldsymbol{a})\ne0\).

Let \(\LL_q(M)\) be the compositum of all the fields \(M_{q,n,a}\)
in \(M^{\sep}\) for all \(n\geq1\) and all such \(a\).
\end{definition}

\begin{remark}

We contend that \(M_{q,n,a}\) exists, and does not depend on a chosen solution over \(M^{\sep}\) to (\ref{eq:langequation}). Indeed, Theorem~\ref{thm:lang} implies that a solution over \(M^{\sep}\) to (\ref{eq:langequation}) exists.
If \(x,y\in T_n(M^{\sep})\) have the same Lang image \(a\), then
\[
 \lambda_{T_n}(yx^{-1})
 =\lambda_{T_n}(y)\lambda_{T_n}(x)^{-1}=1.
\]
Set \(c=yx^{-1}=\sum_{i=0}^{n-1}c_i u^i\) for some elements $c_i \in M^{\sep}$. Since
\(\lambda_{T_n}(c)=1\), we have \(\Phi_q(c)=c\). Comparing
coefficients in the basis \(1,u,\ldots,u^{n-1}\), we deduce that
\[
 c_i^q=c_i\quad(0\leq i<n).
\]
The roots of \(Z^q-Z\) are exactly the elements of \(k=\kk_q\), and thus \(c\in k[C_n]\). Since \(\lambda_{T_n}(c^{-1})=1\), using the same arguments, we see that \(c^{-1}\) belongs to $k[C_n]$. Thus \(c\in(k[C_n])^\times\), and $c$
is the unique element in $(k[C_n])^\times$ such that \(y=cx\).
Multiplication by \(c\) expresses the coordinates of \(y\) as
\(k\)-linear combinations of the coordinates of \(x\), and
multiplication by \(c^{-1}\) gives the reverse expressions. Hence
the two sets of coordinates generate the same field over \(M\).

\end{remark}

The following result provides an explicit construction to generate abelian extensions of $M$.

\begin{proposition}
\label{prop:langabelian}
\leavevmode
\begin{itemize}
\item [(i)] The field $M_{q, n, a}$ is a finite abelian extension of $M$.

\item [(ii)] There is an injective group homomorphism
\[
 \Gal(M_{q,n,a}/M)\hookrightarrow(k[C_n])^\times.
\]

\end{itemize}
\end{proposition}

\begin{proof}

Let \(Y_a=\lambda_{T_n}^{-1}(a)\) be the fiber over
\(a\in T_n(M)\). By \eqref{eq:coordinates}, its coordinate ring is
\[
 R_a=
 \frac{M[X_0,\ldots,X_{n-1},\Delta_n(\boldsymbol X)^{-1}]}
 {\left(X_i^q-\displaystyle\sum_{j=0}^{n-1}
   a_jX_{(i-j)\bmod n}\right)_{0\leq i<n}}.
\]
Since \(Y_a\) is finite \'etale over \(M\), there are finite separable
extensions \(L_1,\ldots,L_r\) of \(M\) such that
\begin{gather*}
 R_a\simeq\prod_{j=1}^{r}L_j,\\
 Y_a\simeq\coprod_{j=1}^{r}\Spec L_j.
\end{gather*}
The solution \(x=(x_0,\ldots,x_{n-1})\in Y_a(M^{\sep})\) thus induces  an
evaluation homomorphism \(\mathrm{ev}_x\colon R_a\to M^{\sep}\),
\(X_i\mapsto x_i\). This homomorphism factors through one component
as follows.
\[
 R_a\xrightarrow{\pi_j}L_j\xhookrightarrow{\iota_j}M^{\sep}.
\]
The morphism \(x\colon\Spec M^{\sep}\to Y_a\) sends the unique point
of \(\Spec M^{\sep}\) to
\[
 \mathfrak m_j=\mathrm{ev}_x^{-1}((0))=\ker\pi_j,
\]
the maximal ideal of functions vanishing at \(x\). Its residue field
is \(R_a/\mathfrak m_j\simeq L_j\), and \(\mathrm{ev}_x\) has image
\(\iota_j(L_j)\). Since
\(\Delta_n(\boldsymbol{x})^{-1}\in M(x_0,\ldots,x_{n-1})\), we have
\[
 L_j \cong \iota_j(L_j) = \operatorname{Image}(\mathrm{ev}_x)
 =M[x_0,\ldots,x_{n-1},\Delta_n(\boldsymbol{x})^{-1}]
 =M(x_0,\ldots,x_{n-1})
 =M_{q,n,a},
\]
where the middle equality uses that the image is a field. Thus
\(M_{q,n,a}\) is a finite separable extension over $M$.

Take an arbitrary element \(\tau\in\Gal(M^{\sep}/M)\). Then $\tau$ acts on the coefficients of
\(M^{\sep}[C_n]\) such that \(\tau(u) = u\). Since the coefficients of \(a\) lie
in \(M\), we have \(\tau(a)=a\). Since
\(\tau(x_i^q)=\tau(x_i)^q\) for every \(i\), we deduce that \(\tau\Phi_q = \Phi_q\tau\). Applying \(\tau\) to \(\Phi_q(x)=ax\), we deduce that
\[
 \Phi_q(\tau(x))=\tau(\Phi_q(x))=\tau(ax)=a\tau(x),
\]
and it thus follows that
\[
 \lambda_{T_n}(\tau(x))=a=\lambda_{T_n}(x).
\]
Therefore $\tau(x)$ and $x$ have the same Lang image. Hence \(\tau(x)x^{-1}\) lies in the kernel of \(\lambda_{T_n}\), and thus
\[
 c_\tau=\tau(x)x^{-1}\in(k[C_n])^\times.
\]

We see that all the coordinates of \(\tau(x)=c_\tau x\) belong to \(M_{q,n,a}\), which implies that
\(M_{q,n,a}\) is normal over \(M\). So \(M_{q,n,a}\) is a finite Galois extension over \(M\).

Since $k[C_n]$ is commutative and the coefficients of every
\(c_\tau\) lie in \(k\), we deduce that
\(c_{\tau\rho}=c_\tau c_\rho\). Thus the map $\Gamma$ from $\Gal(M_{q,n,a}/M)$ to $(k[C_n])^\times$ that
sends \(\tau\) to \(c_\tau\) is a group homomorphism. Since the coordinates of \(x\) generate
the field \(M_{q,n,a}\), the kernel of the homomorphism $\Gamma$ is trivial. Thus $\Gal(M_{q,n,a}/M)$ is isomorphic to a subgroup of $(k[C_n])^\times$, and therefore it is an abelian group, which verifies the assertions.

\end{proof}

\begin{remark}

For the one-variable rational function field \(M=k(t)\), set \(A=k[t]\),
and let \(\mathcal C\) be the Carlitz module which is uniquely determined by
\(\mathcal C_t(X)=tX+X^q\) (see Goss \cite[Chapter~3]{Goss}, Rosen \cite[Chapter~12]{Rosen}, or Thakur \cite[\S2.1]{Thakur} for the construction of the Carlitz module).
For a nonconstant monic polynomial \(\mathfrak m\in A\),
write \(\mathcal C[\mathfrak m]=\ker\mathcal C_{\mathfrak m}\) for the
\(\mathfrak m\)-torsion in \(M^{\sep}\). This is a free rank-one
\(A/(\mathfrak m)\)-module. Hayes \cite{Hayes} proved that there exists an
isomorphism
\[
 \Gal\bigl(M(\mathcal C[\mathfrak m])/M\bigr)
 \simeq (A/(\mathfrak m))^\times.
\]
 
 If \(\xi\) generates
\(\mathcal C[\mathfrak m]\), each automorphism sends \(\xi\) to
\(\mathcal C_b(\xi)\) for a unique residue class
\(b\in(A/(\mathfrak m))^\times\). In Proposition~\ref{prop:langabelian},
the corresponding action is multiplication of a Lang solution \(x\)
by the kernel element \(c_\tau\in(k[C_n])^\times\).

For \(n=1\), we see that \(T_1=\mathbb G_m\). Taking the Lang parameter
\(a=-t\), we deduce from  (\ref{eq:langequation}) that \(x^{q-1}=-t\), which is exactly the same equation for a nonzero Carlitz
\(t\)-torsion point. Thus
\[
 M_{q,1,-t}=M(\mathcal C[t]).
\]

For a nonzero polynomial \(\mathfrak m\in A\), \(M(\mathcal C[\mathfrak m])\) is a finite abelian extension of $M$,
and thus is the compositum of its cyclic subextensions. By
Theorem~\ref{thm:langgeneration} that we will prove below, each such cyclic subextension of
degree \(n\) is a field \(M_{q,n,a}\) for some parameter \(a\).
Therefore every Carlitz torsion field is a finite compositum of
Lang solution fields.

\end{remark}

\subsection{A variation of the normal basis theorem and generation of abelian extensions}

In this subsection, we use the classical normal basis theorem to realize certain units in group algebras as solutions to the Lang equation (\ref{eq:langequation}). The coordinates of such a unit in a fixed basis $1, u, \ldots, u^{n- 1}$ are generators of a cyclic extension of a given field $M$ that contains $\kk_q$. We begin by proving a variation of the normal basis theorem that is part of the classical group algebra method recalled in Suwa \cite{Suwa}.

\begin{lemma}
\label{lem:normalunit}

Let \(E/M\) be a cyclic Galois extension of degree \(n\) such that
\(\Gal(E/M)=\langle\sigma\rangle\). By the normal basis theorem, choose
a normal basis generator \(\theta\in E\) such that
\[
 \theta,\ \sigma(\theta),\ \ldots,\ \sigma^{n-1}(\theta)
\]
form an \(M\)-vector space basis of \(E\). Then
\[
 b=\sum_{i=0}^{n-1}\sigma^i(\theta)u^i\in E[C_n]
\]
is a unit, and \(\sigma(b)=u^{-1}b\).
\end{lemma}
\begin{proof}

Consider the \(E\)-linear map given by multiplication by \(b\).
\[
 m_b\colon E[C_n]\longrightarrow E[C_n],\quad x\longmapsto bx.
\]
Let \(B = (B_{ij}) \) be the matrix of $m_b$ in the ordered \(E\)-basis
\(1,u,\ldots,u^{n-1}\) of \(E[C_n]\). For \(0\leq j<n\),
column \(j\) of \(B\) is the coordinate vector of
\[
 m_b(u^j)=bu^j=\sum_{\ell=0}^{n-1}\sigma^\ell(\theta)u^{\ell+j}.
\]
Since \(u^n=1\), the coefficient of \(u^i\) corresponds to the index
\(\ell=(i-j)\bmod n\). Since \(\sigma^n=1\), we deduce that
\[
 B_{ij}=\sigma^{i-j}(\theta)\quad(0\leq i,j<n).
\]

We define the matrix \(N = (N_{ij})\) by taking column \((-j)\bmod n\) of \(B\) as
column \(j\) of \(N\). More explicitly, for $0 \le i, j < n$, we set
\[
 N_{ij}=B_{i,(-j)\bmod n}=\sigma^{i+j}(\theta)
       =\sigma^i\bigl(\sigma^j(\theta)\bigr).
\]
Write \(\theta_j=\sigma^j(\theta)\) for \(0\leq j<n\). The
\(M\)-embeddings of \(E\) into \(M^{\sep}\) are the powers
\(\sigma^0,\ldots,\sigma^{n-1}\), and \(N_{ij}=\sigma^i(\theta_j)\).
For \(0\leq j,\ell<n\), we see that
\begin{align*}
 (N^{\top}N)_{j\ell}
 &=\sum_{i=0}^{n-1}\sigma^i(\theta_j)\sigma^i(\theta_\ell)\\
 &=\sum_{i=0}^{n-1}\sigma^i(\theta_j\theta_\ell)\\
 &=\Tr_{E/M}(\theta_j\theta_\ell).
\end{align*}

Since \(E\) is a finite separable extension of $M$, the pairing \((x,y)\mapsto\Tr_{E/M}(xy)\) is nondegenerate. The matrix associated with the pairing map in the basis
\(\theta_0,\ldots,\theta_{n-1}\) therefore satisfies
\[
 0\ne\det\bigl(\Tr_{E/M}(\theta_j\theta_\ell)\bigr)_{0\leq j,\ell<n}
 =\det(N^{\top}N)=(\det N)^2.
\]
Hence \(N\) is invertible, and thus \(\det B\ne0\), which proves that \(b\) is a unit in \(E[C_n]\).

For the last assertion, we see that the action of \(\sigma\) on \(E[C_n]\) fixes \(u\) and acts on
the coefficients. Setting \(j=i+1\), we obtain
\begin{align*}
 \sigma(b)
 &=\sum_{i=0}^{n-1}\sigma^{i+1}(\theta)u^i\\
 &=u^{-1}\sum_{j=1}^{n}\sigma^j(\theta)u^j\\
 &=u^{-1}\sum_{j=0}^{n-1}\sigma^j(\theta)u^j\\
 &=u^{-1}b.
\end{align*}
The third equality above holds since \(\sigma^n=1\) and \(u^n=1\), which implies that the term with \(j=n\) equals the term with \(j=0\).

\end{proof}

We now describe the maximal abelian extension of every field $M$ that contains $\kk_q$, using the solutions to the Lang equation (\ref{eq:langequation}).

\begin{theorem}
\label{thm:langgeneration}

Let $M$ be an arbitrary field that contains \(\kk_q\), and let $\LL_q(M)$ be as in Definition~\ref{def:langfield}. Then the maximal abelian extension $M^{\ab}$ of $M$ is exactly $\LL_q(M)$. In particular, every cyclic extension of \(M\) of degree \(n\) is one of the fields \(M_{q,n,a}\) for that same integer \(n\).

\end{theorem}
\begin{proof}
Proposition~\ref{prop:langabelian} implies that \(\LL_q(M)\subseteq M^{\ab}\).
For the converse, let \(E\) be a cyclic extension of degree \(n\) over $M$, and choose
\(\sigma,\theta,b\) as in Lemma~\ref{lem:normalunit}. Set
\begin{equation}\label{eq:normalparameter}
 a=\Phi_q(b)b^{-1}\in E[C_n]^\times.
\end{equation}
Since \(\sigma\) acts on the coefficients and fixes \(u\), for
\(z=\sum_{i=0}^{n-1}z_i u^i\in E[C_n]\), we see that
\[
 \Phi_q(\sigma(z))=\sum_{i=0}^{n-1}\sigma(z_i)^q u^i
 =\sum_{i=0}^{n-1}\sigma(z_i^q)u^i=\sigma(\Phi_q(z)).
\]

It is obvious that \(\Phi_q(u)=u\). Thus
\begin{align*}
 \sigma(a)
 &=\Phi_q(\sigma(b))\sigma(b)^{-1}\\
 &=\Phi_q(u^{-1}b)(u^{-1}b)^{-1}\\
 &=u^{-1}\Phi_q(b)b^{-1}u=a,
\end{align*}
which implies that \(a\in(M[C_n])^\times\). By (\ref{eq:normalparameter}), $\Phi_q(b) = ab$, and thus the unit \(b \in E[C_n]^\times\) is a solution to the Lang equation \eqref{eq:langequation}. By Lemma~\ref{lem:normalunit},
\begin{align*}
b = \sum_{i=0}^{n-1}\sigma^i(\theta)u^i,
\end{align*}
and thus in the basis $1, u, \ldots, u^{n - 1}$, the coordinates of $b$ are $(\theta, \sigma(\theta), \ldots, \sigma^{n-1}(\theta))$. 
Since the coordinates $(\theta, \sigma(\theta), \ldots, \sigma^{n-1}(\theta))$ of $b$ are the Galois conjugates of
\(\theta\) and \(E = M(\theta)\), we deduce that 
\begin{align*}
M_{q,n,a} = M(\theta, \sigma(\theta), \ldots, \sigma^{n-1}(\theta)) = E.
\end{align*}

Now let $H$ be an arbitrary finite abelian extension of $M$, and let $G = \Gal(H/M)$ denote its Galois group. One can write
\begin{align*}
G \cong C_1 \times \cdots \times C_m
\end{align*}
for some cyclic groups $C_i$.

For \(1\leq i\leq m\), let \(\pi_i\colon G\twoheadrightarrow C_i\)
be the \(i\)-th coordinate projection under this isomorphism. For each $1 \le i \le m$, let $K_i=\ker\pi_i \subset G$, the kernel of $\pi_i$, and let $H_i$ be the fixed field of the subgroup $K_i$, i.e., $H_i=H^{K_i}$.

By the Galois correspondence, we know that
\[
 \Gal(H_i/M)\simeq G/K_i\simeq C_i,
\]
and thus \(H_i\) is a finite cyclic extension of $M$. By what we have shown above, $H_i = M_{q, n_i, a_i}$ for some integer $n_i \ge 1$ and some element $a_i \in (M[C_{n_i}])^\times$.

Since \(\bigcap_{i=1}^m K_i=\{1\}\), their compositum is
\[
 H_1\cdots H_m=H^{\bigcap_{i=1}^m K_i}=H^{\{1\}}=H.
\]
Since $H_i = M_{q, n_i, a_i} \subset \LL_q(M)$ for every $1 \le i \le m$, \(\LL_q(M)\) contains $H$, and thus the theorem follows. 

\end{proof}

\begin{remark}

Note that we impose no conditions on $\gcd(n,\operatorname{char}M)$, and thus the above theorem includes cyclic extensions of arbitrary degrees. Theorem \ref{thm:langgeneration} can apply to every field of characteristic \(p\) by simply letting
\(q=p\). No perfectness and finite generation conditions are assumed for $M$.

\end{remark}

\begin{example}\label{ex:diagonal}

In this example, let $M=\kk_2(t_1,t_2)$, the function field in variables $t_1, t_2$ over $\kk_2$. We show how to explicitly generate a wildly ramified extension of $M$ using the Lang equation.

Set
\begin{gather*}
 f=\frac1{t_1+t_2},\\
 z^2-z=f.
\end{gather*}

Let \(D=V(t_1+t_2)\subset\mathbb A^2_{\kk_2}\). Since
\(-t_1=t_1\) in characteristic $2$, \(D\) is the diagonal line
\(t_2=t_1\) that is parametrized by \(r\mapsto(r,r)\). Equivalently, 
\[
 D=\Spec\bigl(\kk_2[t_1,t_2]/(t_1+t_2)\bigr)
 \simeq\mathbb A^1_{\kk_2}.
\]
The polynomial \(t_1+t_2\) vanishes to order one along \(D\), and thus
\(v_D(f)=-1\). We contend that \(f\) cannot be of the form \(h^2-h\) in \(M\). Indeed, assume the contrary, that is, $f = h^2 - h$ for some $h \in M$. If \(h\) has a pole of order \(m\geq1\) along \(D\), then
\(v_D(h)=-m\) and \(v_D(h^2)=2v_D(h)=-2m \ne -1 \). Since these
valuations are distinct, we have
\[
 v_D(h^2-h)=\min\{v_D(h^2),v_D(h)\}=-2m \ne -1 = v_D(f).
\]
If \(h\) has no pole along \(D\), then \(v_D(h^2-h)\geq0 > -1 = v_D(f)\).
In either case, \(v_D(h^2-h)\ne v_D(f)=-1\), a contradiction. Thus \(M(z)\) is a cyclic extension of degree $2$ over $M$. 

Let \(w\) be a normalized extension of \(v_D\) to \(M(z)\), and let $e$ denote
the ramification index. Since \(w|_M=e\,v_D\), we see that
\[
 w(f)=e\,v_D(f)=-e.
\]

If $w(z) \ge 0$, we deduce from the equation \(z^2-z=f\) that \(w(f)= -e \ge 0\), a contradiction. Thus $w(z) < 0$, and therefore \(w(z^2)=2w(z)<w(z)\). Hence
\[
 2w(z)=w(z^2-z)=w(f)=-e.
\]
Since \(w(z)\in\mathbb Z\), the index \(e\) is an even integer. Since
\(1\leq e\leq[M(z):M]=2\), it follows that \(e=2\). Hence the extension \(M(z)\)
is totally ramified along \(D\). The ramification is wild
since the residue characteristic is \(2\).

We now show that $M(z)$ can be obtained using the Lang equation (\ref{eq:langequation}). 
In the group algebra \(M(z)[C_2]\), set
\begin{gather*}
 b=z+(z+1)u,\\
 a=(1+f)+fu.
\end{gather*}
Since \(u^2=1\) and $M$ is of characteristic $2$, we deduce that \(b^2=1\). A straightforward calculation shows that \(\Phi_2(b)b^{-1}=a\). Thus \(x = b\) is a solution to the Lang equation \(\Phi_2(x)=ax\). The coordinates of $b$ are $z$ and $z + 1$, so \(M(z) = M(z, z + 1)= M_{2,2,a}\), which shows that $M(z)$ arises from the solutions to the Lang equation \(\Phi_2(x)=ax\).

\end{example}

\subsection{The maximal abelian extension of the function field in several variables over an ultra-finite field}
\label{sec:combined}

In this subsection, using Theorem \ref{thm:langgeneration}, we explicitly construct the maximal abelian extension of the function field in several variables over an ultra-finite field. 

We maintain the same notation as in \eqref{eq:setup} and Subsection \ref{subsec:langmaps}, and let
\begin{gather*}
 k_s=\kk_{q_s},\\
 K=\up{\kk_{q_s}}.
\end{gather*}
Inside each \(F_s^{\sep}\), let $\LL_s=\LL_{q_s}(F_s)$ be the compositum of all the fields $(F_s)_{q_s,n,a}$ for all $n \ge 1$ and all $a \in (F_s[C_n])^{\times}$. The field $\LL_s$ can be constructed using \eqref{eq:coordinates}. Theorem~\ref{thm:langgeneration} shows that
\(\LL_s=F_s^{\ab}\), where $F_s^{\ab}$ denotes the maximal abelian extension of $F_s$. 

\Needspace{18\baselineskip}
\begin{theorem}
\label{thm:combined}

For each integer \(d\geq1\), the maximal abelian extension of
\(F=K(t_1,\ldots,t_d)\) is
\begin{equation}\label{eq:combined}
 \boxed{\displaystyle
 F^{\ab}=\left(\up{\LL_s}\right)\cap\overline F.}
\end{equation}

More precisely, for any cyclic extension \(H\) of degree \(n\) over $F$, there exist
elements \(a_s\in(F_s[C_n])^\times\) such that for almost all $s \in S$, 
\begin{equation}\label{eq:cyclicshadowlang}
\begin{gathered}
 H_s=(F_s)_{q_s,n,a_s},\\
 H=\left(\up{(F_s)_{q_s,n,a_s}}\right)\cap\overline F,
\end{gathered}
\end{equation}
where \(H_s\) is the $s$-th shadow of \(H\) of the same degree \(n\) given in Theorem \ref{thm:shadows} and Remark \ref{rem:shadows}.

\end{theorem}

\begin{proof}

Since \(\LL_s=F_s^{\ab}\), Theorem~\ref{thm:abtransfer} immediately implies \eqref{eq:combined}.
For the last assertion, for each $s \in S$, take the $s$-th shadow $H_s$ that exists due to
Theorem~\ref{thm:shadows} such that $\Gal(H_s/F_s)$ is a cyclic group that is isomorphic to $\Gal(H/F)$ for almost all $s$. 

By Theorem \ref{thm:langgeneration} with $q = q_s$, we know that there exist \(a_s\in(F_s[C_n])^\times\) such that $H_s = (F_s)_{q_s,n,a_s}$, the field generated by the solutions to the Lang equation $\Phi_{q_s}(x) = a_sx$ over $F_s$. By Theorem~\ref{thm:shadows}(ii), we immediately obtain
\begin{align*}
H= \left(\up{H_s}\right)_{\alg} = \left(\up{(F_s)_{q_s,n,a_s}}\right)\cap\overline F.
\end{align*}

\end{proof}

\begin{remark}
\label{rem:quantifiers}

Note that the constant field $K$ can have characteristic either $0$ or $p > 0$, and Theorem \ref{thm:combined} is valid in either case.

\end{remark}

\subsection{General function fields}

In this subsection, we generalize the main results proved in the previous sections to general function fields.

\begin{theorem}
\label{thm:general}

Let \(K=\up{k_s}\) for an arbitrary family of fields
\((k_s)_{s\in S}\), where the fields \(k_s\) may have characteristic zero
or positive characteristic.

Let \(E\) be a finitely generated and separably generated field over $K$. Choose a
separating transcendence basis \(\ttuple\), and set \(F=K(\ttuple)\)
and \(F_s=k_s(\ttuple)\). Then \(E\) is a finite separable extension over $F$. Choose
$s$-th shadows \(E_s/F_s\), following Theorem~\ref{thm:shadows}, and set
\[
 \cU(E)=\up{E_s}=\cU(F)E.
\]
Choose an algebraic closure $\overline E$ of $E$ as in (\ref{eq:ambient}) in Section \ref{sec:setup} with $E$ in place of $F$.

\begin{itemize}

\item [(i)] Every finite separable extension \(H/E\) in \(\overline E\) has shadows
\(H_s/E_s\) that are finite separable of degree \([H:E]\) for almost all
\(s\), and \(\bigl(\up{H_s}\bigr)\cap\overline E=H\). If \(H\) is
a Galois extension over $E$, then \(H_s\) is a Galois extension over $E_s$ with the same Galois group $\Gal(H/E)$ for almost all
\(s\).

\item [(ii)] Furthermore,
\begin{equation}\label{eq:generalab}
 E^{\ab}=\left(\up{E_s^{\ab}}\right)\cap\overline E.
\end{equation}

\item [(iii)] Suppose further that \(\operatorname{char}k_s=p_s>0\) for almost all \(s\).
For almost all $s$, choose a finite subfield \(\kk_{q_s}\subseteq k_s\)
and put \(\LL_s=\LL_{q_s}(E_s)\) for some power $q_s$ of $p_s$. Then
\begin{equation}\label{eq:generallang}
 E^{\ab}=\left(\up{\LL_s}\right)\cap\overline E.
\end{equation}

\end{itemize}

\end{theorem}
\begin{proof}
Choose a primitive element \(\alpha\) of the extension \(H/E\), and write
\(\alpha=[\alpha_s]\) in \(\Omega\). Set \(H_s=E_s(\alpha_s)\).
Since \(F\subseteq E\subseteq H\) and \(\cU(E)=\cU(F)E\), we have
the tower
\[
 \cU(F)\subseteq\cU(E)\subseteq\cU(F)H.
\]
Since both extensions \(E/F\) and \(H/F\) are finite separable, we deduce from \eqref{eq:disjoint}
that
\begin{gather*}
 [\cU(F)H:\cU(F)]=[H:F],\\
 [\cU(E):\cU(F)]=[E:F].
\end{gather*}
Applying the tower law to \(\cU(F)\subseteq\cU(E)\subseteq\cU(F)H\)
and to \(F\subseteq E\subseteq H\), we see that
\begin{equation}\label{eq:relative-shadow-degree}
 [\cU(F)H:\cU(E)]
 =\frac{[\cU(F)H:\cU(F)]}{[\cU(E):\cU(F)]}
 =\frac{[H:F]}{[E:F]}=[H:E].
\end{equation}

Set \(m=[H:E]\), and let \(f\in E[Z]\) be the monic minimal
polynomial of \(\alpha\). Since \(H=E(\alpha)\) and
\(\cU(E)=\cU(F)E\), we have \(\cU(E)(\alpha)=\cU(F)H\).
If \(g\) is the monic minimal polynomial of \(\alpha\) over
\(\cU(E)\), then \eqref{eq:relative-shadow-degree} gives
\[
 \deg g=[\cU(E)(\alpha):\cU(E)]=[H:E]=\deg f.
\]
Since \(g\) divides \(f\) in \(\cU(E)[Z]\) and both $f, g$ are monic, we deduce that
\(g=f\). Thus \(f\) is irreducible over \(\cU(E)\). 

Choose monic polynomials
\(f_s\in E_s[Z]\) of degree \(m\) such that $f = [f_s]$. By \L o\'s's theorem, \(f_s\) is irreducible and
separable for almost all \(s\). The equality \(f(\alpha)=0\)
implies that \(f_s(\alpha_s)=0\) for almost all \(s\). Thus \(f_s\) is the
minimal polynomial of \(\alpha_s\) over \(E_s\), and \([H_s:E_s]=m\) for almost all $s$. Expanding in powers of \(\alpha_s\) as in the proof of
Theorem~\ref{thm:shadows}, we deduce that \(\up{H_s}=\cU(E)(\alpha)=\cU(F)H\).
By Theorem~\ref{thm:shadows}(ii), the algebraic part of
\(\cU(F)H\) over \(F\) is exactly \(H\). Algebraicity over \(E\) and over \(F\) is equivalent since \(E/F\) is finite, and thus 
\[
 \left(\up{H_s}\right)\cap\overline E=H.
\]

Suppose that \(H\) is Galois over $E$, and set \(G=\Gal(H/E)\). For each
\(\sigma\in G\), write \(\sigma(\alpha)=r_\sigma(\alpha)\) with
\(r_\sigma\in E[Z]\) of degree less than \(m\). Choose representatives
\(r_{\sigma,s}\in E_s[Z]\) of the coefficients using
\(\cU(E)=\up{E_s}\) such that $r_\sigma = [r_{\sigma, s}]$. In writing \(\sigma\tau=\sigma\circ\tau\), we see that
\begin{gather}
 f(r_\sigma(\alpha))=0,\notag\\
 r_\sigma(\alpha)\ne r_\tau(\alpha)\quad(\sigma\ne\tau),
 \label{eq:relative-shadow-distinctness}\\
 r_{\sigma\tau}(\alpha)=\sigma(r_\tau(\alpha))
 =r_\tau(r_\sigma(\alpha)).\notag
\end{gather}
The inequality \eqref{eq:relative-shadow-distinctness} above holds since
\(H=E(\alpha)\). The last equality holds because \(\sigma\) fixes the coefficients
of \(r_\tau\). Since \(G\) is finite, all these identities and
inequalities hold for the representatives on a single set in the ultrafilter \(\cD\)
on which \(f_s\) is also the minimal polynomial of \(\alpha_s\).

On this set, \(r_{\sigma,s}(\alpha_s)\) is a root of \(f_s\) in
\(H_s=E_s(\alpha_s)\), and thus \(\sigma_s(\alpha_s)=r_{\sigma,s}(\alpha_s)\)
defines an \(E_s\)-automorphism \(\sigma_s\) of \(H_s\). These maps
fix \(E_s\) in the tower \(F_s\subseteq E_s\subseteq H_s\), and thus
 \[
 (\sigma_s\circ\tau_s)(\alpha_s)
 =r_{\tau,s}(r_{\sigma,s}(\alpha_s))
 =(\sigma\tau)_s(\alpha_s).
\]

 On the common set of indices $s$ above,
\eqref{eq:relative-shadow-distinctness} gives
\[
 \sigma_s(\alpha_s)=r_{\sigma,s}(\alpha_s)
 \ne r_{\tau,s}(\alpha_s)=\tau_s(\alpha_s)
 \quad(\sigma\ne\tau).
\]
Thus the map that sends each \(\sigma \in G\) to \(\sigma_s\)
is injective, and thus the image of the map consists of \(|G|=[H:E]=m\) distinct $E_s$-automorphisms.
Since \([H_s:E_s]=m\), the extension \(H_s/E_s\) is Galois, and thus the map
\(\sigma\mapsto\sigma_s\) is an isomorphism for almost all \(s\).

We now prove part (ii). We first show that an analogue of Lemma~\ref{lem:algpart} with $E$ in place of $F$ holds. 

Let \(E_s\subseteq L_s\subseteq\overline{F_s}\), and suppose that
\(L_s/E_s\) is separable for almost all \(s\). Since \(E_s/F_s\) is
finite separable for almost all \(s\), transitivity of separability
in the tower of fields
\[
 F_s\subseteq E_s\subseteq L_s
\]
shows that \(L_s/F_s\) is separable for almost all \(s\). 

Set
\(L=\up{L_s}\). Since \(E\) is finite over $F$, an element of \(L\) is
algebraic over \(E\) if and only if it is algebraic over \(F\).
Thus the algebraic part of \(L\) over \(E\) is
\[
 L_{\alg}=L\cap\overline E=L\cap\overline F.
\]
By Lemma~\ref{lem:algpart}, each element \(\beta\in L_{\alg}\) is separable
over \(F\). The minimal polynomial of \(\beta\) over \(E\) divides
its separable minimal polynomial over \(F\), and thus \(\beta\) is
separable over \(E\). Hence \(L_{\alg}\) is separable over $E$.

Suppose \(L_s/E_s\) is Galois for almost all \(s\). We use similar arguments as in the proof of Lemma~\ref{lem:algpart} with  \(E\) in place of $F$ to show that $L_{\alg}$ is normal over $E$. Indeed, let \(\beta=[\beta_s]\in L_{\alg}\), where \(\beta_s\in L_s\), and let
\(g\in E[Z]\) be the monic minimal polynomial of \(\beta\) of degree
\(r\) over $E$. Applying \eqref{eq:relative-shadow-degree} to \(H=E(\beta)\), we deduce that \(g\) is also irreducible over \(\cU(E)\). Take monic
coefficient representatives \(g_s\in E_s[Z]\) of degree \(r\) such that $g = [g_s]$.
By \L o\'s's theorem, \(g_s\) is irreducible for almost all \(s\).
Since \(g(\beta)=0\), we also have \(g_s(\beta_s)=0\) for almost all
\(s\). Hence \(g_s\) is the minimal polynomial of \(\beta_s\) over
\(E_s\) for almost all \(s\).

On a set in \(\cD\) where these assertions hold and \(L_s/E_s\) is
Galois, \(g_s\) splits into linear factors as
\[
 g_s(Z)=\prod_{j=1}^{r}(Z-\beta_{j,s})
\]
for some elements $\beta_{j,s}\in L_s$. Taking ultraproduct classes, we see that
\[
 g(Z)=[g_s(Z)] = \prod_{j=1}^{r}(Z-[\beta_{j,s}])\quad\text{in }L[Z].
\]
Since all the roots \([\beta_{j,s}]\) belong to \(L\) and are algebraic over \(E\), we deduce that
every root \([\beta_{j,s}]\) belongs to \(L_{\alg}\). Thus \(L_{\alg}\) is
normal over $E$, and thus \(L_{\alg}/E\) is Galois. 

Using the same arguments as in the proofs of
Proposition~\ref{prop:abelianpart} and
Theorem~\ref{thm:abtransfer} with \(E\) in place of $F$, we immediately obtain
\eqref{eq:generalab}, which verifies part (ii). 

For part (iii), note that for almost all \(s\), \(E_s\) contains \(\kk_{q_s}\) as a subfield, and it thus follows from Theorem~\ref{thm:langgeneration} that
\(\LL_s=E_s^{\ab}\). Substituting
these $s$-component fields in \eqref{eq:generalab}, we deduce that
\eqref{eq:generallang} holds.

\end{proof}

\begin{remark}

In the case of an ultra-finite \(K\), since $K$ is perfect, every finitely generated extension of a perfect field admits a separating transcendence basis, and thus one can choose a transcendence basis $t_1, \ldots, t_d$ of $E/K$ such that $E$ is a finite separable extension over $K(t_1, \ldots, t_d)$.

\end{remark}

\begin{corollary}

We maintain the ultraproduct setup of Section~\ref{sec:setup}. Suppose that every field \(k_s\) has positive
characteristic \(p_s\), and define
\[
 \LL_s=\LL_{p_s}(F_s)
 =\mathop{\mathrm{Compositum}}_{\substack{m\geq1\\a\in(F_s[C_m])^\times}}
 (F_s)_{p_s,m,a}.
\]
Then
\[
 F^{\ab}=\left(\up{\LL_s}\right)\cap\overline F.
\]

\end{corollary}

\begin{remark}

Note that the above result includes the case when $K$ is of characteristic zero, which is equivalent to the condition that
\(\{s:p_s>N\}\in\cD\) for every positive integer \(N\).
\end{remark}
\begin{proof}

Theorem~\ref{thm:langgeneration} implies that \(\LL_s=F_s^{\ab}\), and thus Corollary~5.14 follows immediately from Theorem \ref{thm:abtransfer}.
\end{proof}

\begin{example}[An Artin--Schreier shadow]
\label{ex:artin-schreier-shadow}

Suppose \(\operatorname{char}k_s=p\) for all \(s\), and take \(d=2\).
Let \(K=\up{k_s}\), \(F=K(t_1,t_2)\), and \(F_s=k_s(t_1,t_2)\).
Write \(f=1/(t_1+t_2)\) in each of these rational function fields.
For every \(s\), choose \(z_s\in\overline{F_s}\) satisfying
\[
 z_s^p-z_s=f,
\]
and set
\[
 H_s=F_s(z_s).
\]

Let \(D_s=V(t_1+t_2)\subseteq\mathbb A^2_{k_s}\). This line is
parametrized by \(r\mapsto(r,-r)\), and
\(k_s[t_1,t_2]/(t_1+t_2)\simeq k_s[t_1]\). The function \(t_1+t_2\)
vanishes to order one along \(D_s\), so \(v_{D_s}(f)=-1\).
If \(h\in F_s\) has a pole of order \(m\geq1\) along \(D_s\), then
\[
 v_{D_s}(h^p-h)=\min\{p\,v_{D_s}(h),v_{D_s}(h)\}=-pm.
\]
If \(h\) has no pole along \(D_s\), then \(v_{D_s}(h^p-h)\geq0\).
Thus \(f\) is never \(h^p-h\) in \(F_s\). All roots of \(Z^p-Z-f\)
are \(z_s+c\) for \(c\in\kk_p\). Hence \(H_s/F_s\) is Galois, and
\(\tau\mapsto\tau(z_s)-z_s\) embeds its nontrivial Galois group
into \((\kk_p,+)\). In particular, \(H_s/F_s\) is cyclic of degree \(p\).

Let \(w_s\) be a normalized valuation of \(H_s\) above \(v_{D_s}\),
with ramification index \(e_s\). Then \(w_s(f)=-e_s<0\), so
\(w_s(z_s)<0\) and
\[
 p\,w_s(z_s)=w_s(z_s^p-z_s)=-e_s.
\]
Since \(w_s(z_s)\in\mathbb Z\) and \(1\leq e_s\leq p\), we have
\(e_s=p\). Thus \(H_s/F_s\) is totally and wildly ramified along \(D_s\).

We can also give a Lang equation for \(H_s\) explicitly. In
\(\kk_p[C_p]\), let \(C_p=\langle u\rangle\) and \(v=u-1\), so
\(v^p=0\). Define
\begin{gather*}
 B(X)=\sum_{j=0}^{p-1}\binom{X}{j}v^j,\\
 \binom{X}{j}=\frac{X(X-1)\cdots(X-j+1)}{j!}\quad(1\leq j<p),
\end{gather*}
with \(\binom{X}{0}=1\). The binomial convolution identity gives
\(B(X+Y)=B(X)B(Y)\), since all terms in \(v^p\) and higher powers vanish.
Thus \(B(X)\) is a unit with inverse \(B(-X)\). Put
\begin{gather*}
 a_s=B(f)\in(F_s[C_p])^\times,\\
 b_s=B(z_s)\in(H_s[C_p])^\times.
\end{gather*}
The coefficient Frobenius fixes \(v\) and the coefficients of the
binomial polynomials. Therefore
\[
 \Phi_p(b_s)=B(z_s^p)=B(z_s+f)=a_s b_s.
\]
The coefficient of \(v\) in \(b_s\) is \(z_s\). The change of basis
from \(1,v,\ldots,v^{p-1}\) to \(1,u,\ldots,u^{p-1}\) is invertible
over \(\kk_p\), so the coordinates of \(b_s\) in the latter basis
also generate \(H_s\). It follows that \(H_s=(F_s)_{p,p,a_s}\).
For \(p=2\), this gives \(a_s=(1+f)+fu\), the parameter in
Example~\ref{ex:diagonal}.
On \(\mathbb A^2_{k_s}\setminus D_s\), the parameter \(a_s\) is regular
and invertible, and hence the Lang pullback there is finite \'etale.

Now let \(z=[z_s]\). Then \(z^p-z=f\) by coordinatewise evaluation.
Over \(F\), the same valuation calculation at
\(D=V(t_1+t_2)\subseteq\mathbb A^2_K\) shows that \(H=F(z)\) is
cyclic of degree \(p\) and totally and wildly ramified along \(D\).
With \(a=B(f)\in(F[C_p])^\times\), the same Lang calculation gives
\(H=F_{p,p,a}\). Since the \(z_s\) represent the primitive element
\(z\), the \(H_s\) are the shadows of \(H\) over \(F\). Theorem~\ref{thm:shadows} gives
\begin{gather*}
 \up{H_s}=\cU(F)H,\\
 H=\left(\up{H_s}\right)\cap\overline F.
\end{gather*}
\end{example}

\section{Pseudofinite constant fields}\label{sec:pseudofinite}

Recall that a field is called \textit{pseudofinite} if it is infinite and satisfies every
first-order sentence true in all finite fields. By Ax's characterization
\cite{Ax}, this is equivalent to being perfect, pseudo-algebraically
closed, and having a unique extension of each finite degree inside a
fixed algebraic closure. In particular, its absolute Galois group is
isomorphic to \(\widehat{\mathbb Z}\). A pseudofinite field is therefore
not algebraically closed. The class of pseudofinite fields is elementary
and is closed under ultraproducts.

In this section, we generalize Theorem \ref{thm:combined} to function fields in several variables over pseudofinite fields. 

\begin{corollary}
\label{cor:pseudofinite-lang}
Let \(K\) be a pseudofinite field and put \(F=K(t_1,\ldots,t_d)\).

\begin{itemize}
\item[(i)] If \(\operatorname{char}K=p>0\), then $F^{ab} = \LL_p(F)$ is the compositum of all the fields $F_{p,m,a}$ for all integers $m \ge 1$ and all elements $a\in(F[C_m])^{\times}$. Here \(F_{p,m,a}\) is the Lang field generated over $F$ by the coordinates of a unit solution of the Lang equation that is given by
\begin{gather*}
\begin{cases}
 x_i^p=\sum_{j=0}^{m-1}a_jx_{(i-j)\bmod m}\quad(0\leq i<m),\\
 \Delta_m(\boldsymbol{x})\ne0,
 \end{cases}
\end{gather*}
where \(a=\sum_j a_ju^j\) and \(\Delta_m(\boldsymbol a)\ne0\).

\item[(ii)] Choose an elementary embedding of \(K\) into an ultraproduct
\(\widetilde K=\up{k_s}\) of finite fields \(k_s=\kk_{q_s}\). Set
\(F_s=k_s(t_1,\ldots,t_d)\) and \(\widetilde F=\widetilde K(t_1,\ldots,t_d)\).
With compatible algebraic closures as in Section~\ref{sec:setup}, $F_s^{ab} = \LL_{q_s}(F_s)$ is the compositum of all the fields $(F_s)_{q_s,m,a_s}$ for all integers $m \ge 1$ and all elements $a_s \in(F_s[C_m])^\times$ for almost all $s$, and
\begin{gather*}
 F^{\ab}=\left(\up{F_s^{\ab}}\right)\cap\overline F
        =\left(\up{\LL_{q_s}(F_s)}\right)\cap\overline F.
\end{gather*}
\end{itemize}
\end{corollary}
\begin{proof}

Part (i) is straightforward by applying Theorem~\ref{thm:langgeneration} with \(q=p\) and using
\(\mathbb F_p\subset F\). 

For (ii), every finite subset of the elementary diagram of \(K\)
is realized in a finite field. Indeed, existentially quantifying
the finitely many named elements gives a sentence true in \(K\).
If it were false in every finite field, its negation would hold in
\(K\) by pseudofiniteness. Index the fields \(k_s\) by the finite
subsets \(s\) of the diagram, and take an ultrafilter containing all
sets \(\{s:s_0\subseteq s\}\) for finite \(s_0\). By \L o\'s's theorem,
the interpretations of the named elements give the elementary
embedding \(K\hookrightarrow\widetilde K\).

Let \(f(Z)\) be an irreducible polynomial in $F[Z]$. Clearing denominators and taking
the primitive part, we obtain the polynomial \(P=cf\in K[t_1,\ldots,t_d,Z]\) for some
\(c\in F^\times\). By Gauss's lemma, \(P\) is irreducible. Set
\(\boldsymbol X=(t_1,\ldots,t_d,Z)\), let \(N=\deg_{\mathrm{tot}}P\) (the total degree of $P$),
and write \(I_b=\{\alpha\in\mathbb Z_{\geq0}^{d+1}:|\alpha|\leq b\}\). One can write
\[
 P=\sum_{\alpha\in I_{2N}}p_\alpha\boldsymbol X^\alpha,
\]
where we let \(p_\alpha=0\) for all \(|\alpha|>N\). In any extension field of
\(K\), both factors of a nontrivial factorization of \(P\) have
total degree at most \(N\). Thus \(P\) is reducible exactly when
there are coefficient tuples \((b_\beta)_{\beta\in I_N}\) and
\((c_\gamma)_{\gamma\in I_N}\) satisfying the following conditions
\begin{gather*}
 \bigwedge_{\alpha\in I_{2N}}
 \left(p_\alpha=
 \sum_{\substack{\beta,\gamma\in I_N\\\beta+\gamma=\alpha}}
 b_\beta c_\gamma\right),\\
 \bigvee_{\beta\in I_N\setminus\{0\}}(b_\beta\ne0),\\
 \bigvee_{\gamma\in I_N\setminus\{0\}}(c_\gamma\ne0).
\end{gather*}
Note that the first condition expresses equality of coefficients, and the last
two conditions require both factors to be nonconstant. Since the index sets
are finite, existentially quantifying the two tuples gives a
first-order formula with parameters \(p_\alpha\in K\). This formula
is false in \(K\). Since $K$ elementarily embeds into $\widetilde{K}$, the formula is also false in \(\widetilde K\).
Thus \(P\) is irreducible in \(\widetilde K[t_1,\ldots,t_d,Z]\).
Since \(P\) has positive \(Z\)-degree, we deduce from Gauss's lemma that $P$ is also
irreducible over \(\widetilde F\), and therefore \(f=c^{-1}P\) is 
irreducible over \(\widetilde F\).

Choose an algebraic closure \(\overline F\) inside the algebraic closure \(\overline{\widetilde F}\) that is chosen as in Section \ref{sec:setup}. For a finite separable extension \(H/F\) inside \(\overline F\),
choose a primitive element \(\beta\) of \(H/F\) and let \(g\in F[Z]\)
be its monic minimal polynomial. Since \(g\) remains irreducible over
\(\widetilde F\), it is also the minimal polynomial of \(\beta\)
over \(\widetilde F\). Since \(\widetilde F H=\widetilde F(\beta)\),
we deduce that
\[
 [\widetilde F H:\widetilde F]
 =[\widetilde F(\beta):\widetilde F]=\deg g=[H:F].
\]

If \(H\) is Galois over $F$, then \(H\) is the splitting field of \(g\)
over \(F\), and thus \(\widetilde F H\) is the splitting field of \(g\)
over \(\widetilde F\). Each Galois element \(\tau\in\Gal(\widetilde F H/\widetilde F)\)
permutes the roots of \(g\), and therefore preserves \(H\).
The restriction map
\[
 \operatorname{res}\colon\Gal(\widetilde F H/\widetilde F)
 \longrightarrow\Gal(H/F),\quad \tau\longmapsto\tau|_H
\]
is injective because \(\widetilde F\) and \(H\) generate
\(\widetilde F H\). Both extensions $\widetilde F H/\widetilde F$ and $H/F$ are Galois, and their degrees satisfy
\[
 \bigl|\Gal(\widetilde F H/\widetilde F)\bigr|
 =[\widetilde F H:\widetilde F]=[H:F]=\lvert\Gal(H/F)\rvert.
\]
Thus the restriction map \(\operatorname{res}\) is an isomorphism.
In particular, \(F^{\ab}\subseteq\widetilde F^{\ab}\cap\overline F\).
Conversely, take an arbitrary element \(\alpha\in\widetilde F^{\ab}\cap\overline F\).
Let \(m_\alpha(Z)\in F[Z]\) be the monic minimal polynomial of \(\alpha\) over \(F\).
It remains irreducible over \(\widetilde F\), and so it is also the minimal
polynomial of \(\alpha\) over \(\widetilde F\). Since
\(\widetilde F(\alpha)/\widetilde F\) is abelian, it is Galois, and thus
\(m_\alpha(Z)\) is separable over \(\widetilde F\). A repeated root of
\(m_\alpha(Z)\) over \(F\) would remain repeated after extending scalars to
\(\widetilde F\). Thus \(m_\alpha(Z)\) is also separable over \(F\), and therefore
\(F(\alpha)/F\) is separable. Let \(H\) be the Galois closure of
$F(\alpha)$ over $F$, and let \(\alpha_1=\alpha,\alpha_2,\ldots,\alpha_r\)
be the roots of \(m_\alpha(Z)\). Then \(H=F(\alpha_1,\ldots,\alpha_r)\), and
hence
\[
 \widetilde F H=\widetilde F(\alpha_1,\ldots,\alpha_r).
\]
Since \(\widetilde F(\alpha)\) is normal over \(\widetilde F\),
\(m_\alpha(Z)\) splits over \(\widetilde F(\alpha)\). Hence every root
\(\alpha_j\) belongs to \(\widetilde F(\alpha)\). Conversely,
\(\alpha=\alpha_1\) belongs to \(\widetilde F H\). Thus
\[
 \widetilde F H=\widetilde F(\alpha).
\]
Applying the degree equality to both finite separable extensions
\(H/F\) and \(F(\alpha)/F\), we deduce that
\begin{align*}
 [H:F]&=[\widetilde F H:\widetilde F]\\
      &=[\widetilde F(\alpha):\widetilde F]\\
      &=[F(\alpha):F].
\end{align*}
Since \(F(\alpha)\subseteq H\), it follows that \(H=F(\alpha)\), and the restriction
isomorphism \(\operatorname{res}\) shows that \(F(\alpha)/F\) is abelian, and thus $\alpha \in F^{\ab}$. Therefore
\[
 F^{\ab}=\widetilde F^{\ab}\cap\overline F.
\]

By Theorem~\ref{thm:langgeneration}, \(F_s^{\ab}=\LL_{q_s}(F_s)\). Applying
Theorem~\ref{thm:abtransfer} to \(\widetilde F\) and intersecting
with \(\overline F\), we obtain part (ii).

\end{proof}

\begin{remark}
A pseudofinite field is elementarily equivalent to an ultraproduct of
finite fields, but this does not supply an isomorphism with a specified
ultraproduct. Elementary equivalence alone does not identify maximal
abelian extensions. For an arbitrary pseudofinite constant field of
characteristic zero, the Lang equations in positive characteristics cannot
be written directly over that field. The componentwise description in Corollary~\ref{cor:pseudofinite-lang}(ii)
applies in characteristic zero via an elementary embedding of \(K\)
into an ultraproduct of finite fields. The Lang equations in this
description are defined over the component fields \(F_s\).
\end{remark}

We now combine Theorem~\ref{thm:general} and
Corollary~\ref{cor:pseudofinite-lang} to treat general function fields
over pseudofinite constant fields.

\begin{theorem}[General function fields over pseudofinite constants]
\label{thm:pseudofinite-general}
Let \(K\) be a pseudofinite field, and let \(E/K\) be a finitely generated
and separably generated extension. Choose a separating transcendence
basis \(\ttuple\) of \(E/K\), and choose an elementary embedding
\(K\hookrightarrow\widetilde K=\up{k_s}\) as in
Corollary~\ref{cor:pseudofinite-lang}, where \(k_s=\kk_{q_s}\) is finite.
Set
\begin{gather*}
 F=K(\ttuple),\\
 \widetilde F=\widetilde K(\ttuple),\\
 F_s=k_s(\ttuple).
\end{gather*}
When \(\ttuple\) is empty, these are \(K,\widetilde K,k_s\), respectively.
In \(\Omega=\up{\overline{F_s}}\), choose compatible algebraic closures
\(\overline F\subseteq\overline{\widetilde F}\) as in
Corollary~\ref{cor:pseudofinite-lang}. Regard \(E\) as a subfield of
\(\overline F\), and put \(\widetilde E=\widetilde F E\).
Take \(\overline E=\overline F\) and
\(\overline{\widetilde E}=\overline{\widetilde F}\). Choose a primitive
element \(\beta=[\beta_s]\) for \(E/F\) and set \(E_s=F_s(\beta_s)\).

\begin{itemize}
\item[(i)] For almost all \(s\), \(E_s/F_s\) is finite separable of degree
\([E:F]\). Let \(H/E\) be any finite separable extension in
\(\overline E\). Choose a primitive element \(\alpha=[\alpha_s]\) for
\(H/E\), and put \(H_s=E_s(\alpha_s)\). For almost all \(s\),
\(H_s/E_s\) is finite separable of degree \([H:E]\). Moreover,
\[
 \left(\up{H_s}\right)\cap\overline E=H.
\]
If \(H/E\) is Galois, then \(H_s/E_s\) is Galois with Galois group
isomorphic to \(\Gal(H/E)\) for almost all \(s\).

\item[(ii)] The maximal abelian extension of \(E\) satisfies
\begin{align}
 E^{\ab}&=\left(\up{E_s^{\ab}}\right)\cap\overline E\notag\\
        &=\left(\up{\LL_{q_s}(E_s)}\right)\cap\overline E.
 \label{eq:pseudofinite-general-ab}
\end{align}
Here \(\LL_{q_s}(E_s)\) is the compositum of the fields generated by
coordinates of unit solutions of the Lang equations over \(E_s\), as
in Definition~\ref{def:langfield}.

\item[(iii)] If \(\operatorname{char}K=p>0\), then
\[
 E^{\ab}=\LL_p(E).
\]
\end{itemize}
\end{theorem}

\begin{proof}
By the proof of Corollary~\ref{cor:pseudofinite-lang}(ii), every
irreducible polynomial in \(F[Z]\) remains irreducible over
\(\widetilde F\). When \(F=K\), this follows directly from the
elementary embedding. Thus, for every finite separable
extension \(A/F\) in \(\overline F\), the extension
\(\widetilde F A/\widetilde F\) is separable and
\[
 [\widetilde F A:\widetilde F]=[A:F].
\]
Moreover, an element of \(\overline F\) that is separable over
\(\widetilde F\) is separable over \(F\), since its minimal polynomial
over \(F\) is also its minimal polynomial over \(\widetilde F\).

For a finite separable extension \(H/E\), set \(\widetilde H=\widetilde F H\).
Both \(E/F\) and \(H/F\) are finite separable. Applying the tower law, we deduce that
\begin{align}
 [\widetilde H:\widetilde E]
 &=\frac{[\widetilde F H:\widetilde F]}{[\widetilde F E:\widetilde F]}
 \notag\\
 &=\frac{[H:F]}{[E:F]}\notag\\
 &=[H:E].
 \label{eq:pseudofinite-relative-degree}
\end{align}
If \(H/E\) is Galois, then \(\widetilde H/\widetilde E\) is also Galois,
since a separable polynomial over \(E\) with splitting field \(H\)
has splitting field \(\widetilde H\) over \(\widetilde E\).
Every \(\widetilde E\)-automorphism of \(\widetilde H\) permutes the roots
of this polynomial and therefore preserves \(H\). The restriction map $\Gal(\widetilde H/\widetilde E)
 \rightarrow\Gal(H/E)$ is
injective since \(\widetilde H=\widetilde E H\), and it thus follows from
\eqref{eq:pseudofinite-relative-degree} that
\begin{equation}
 \Gal(\widetilde H/\widetilde E)
 \cong \Gal(H/E).
 \label{eq:pseudofinite-relative-galois}
\end{equation}

Suppose first that \(\ttuple\) is nonempty. Since \(\widetilde E/\widetilde F\)
is finite separable, \(\ttuple\) is a separating transcendence basis
of \(\widetilde E/\widetilde K\). The fields \(E_s\) and
\(H_s\) are the shadows of \(\widetilde E/\widetilde F\) and
\(\widetilde H/\widetilde E\), respectively. By
Theorems~\ref{thm:shadows} and~\ref{thm:general}, their degrees
and Galois groups are as asserted, using
\eqref{eq:pseudofinite-relative-degree} and
\eqref{eq:pseudofinite-relative-galois}. These theorems also give
\begin{gather}
 \left(\up{H_s}\right)\cap\overline{\widetilde E}
   =\widetilde H,\label{eq:pseudofinite-enlarged-shadow}\\
 \left(\up{E_s^{\ab}}\right)\cap\overline{\widetilde E}
   =\widetilde E^{\ab}.\label{eq:pseudofinite-enlarged-ab}
\end{gather}

If \(\ttuple\) is empty, \(\widetilde F=\up{k_s}\). Applying
\L o\'s's theorem to the minimal polynomial of \(\beta\) over
\(\widetilde F\), and expanding in powers of \(\beta_s\) as in the
proof of Theorem~\ref{thm:shadows}, we deduce that
\(\widetilde E=\up{E_s}\) and \([E_s:k_s]=[E:K]\) for almost all \(s\).
The same argument with the minimal polynomial of \(\alpha\) over
\(\widetilde E\) gives \(\widetilde H=\up{H_s}\) and
\([H_s:E_s]=[H:E]\) for almost all \(s\).
The absolute Galois groups of \(E\) and \(\widetilde E\) are closed
subgroups of \(\widehat{\mathbb Z}\), since \(E/K\) and
\(\widetilde E/\widetilde K\) are finite extensions of pseudofinite
fields. Thus the finite extensions of \(E\) and those of each finite field
\(E_s\) are cyclic, and therfore their degrees give the Galois group assertion.
Equation~\eqref{eq:pseudofinite-enlarged-shadow} follows from
\(\widetilde H=\up{H_s}\), and \eqref{eq:pseudofinite-enlarged-ab}
follows from \(\widetilde E^{\ab}=\overline{\widetilde E}\) and
\(E_s^{\ab}=\overline{F_s}\).

To descend \eqref{eq:pseudofinite-enlarged-shadow}, take an arbitrary element
\(\gamma\in\widetilde H\cap\overline E\).
Since \(\overline E=\overline F\), the element \(\gamma\) is algebraic over
\(F\). Its monic minimal polynomial over \(F\) remains irreducible over
\(\widetilde F\) and vanishes at \(\gamma\), and thus it is also the monic
minimal polynomial of \(\gamma\) over \(\widetilde F\). Since
\(\widetilde H/\widetilde F\) is separable, this polynomial has distinct
roots in \(\overline{\widetilde F}\), and hence in \(\overline F\).
Thus \(\gamma\) is separable over \(F\), and we can apply
\eqref{eq:pseudofinite-relative-degree} to \(H(\gamma)/E\).
Since \(\widetilde F H(\gamma)=\widetilde H\), we obtain
\[
 [H(\gamma):E]=[\widetilde H:\widetilde E]=[H:E].
\]
It follows that \(\widetilde H\cap\overline E=H\). Forming the intersection of
\eqref{eq:pseudofinite-enlarged-shadow} with \(\overline E\), we obtain part (i).

For part (ii), the restriction isomorphism
\eqref{eq:pseudofinite-relative-galois} shows that
\(E^{\ab}\subseteq\widetilde E^{\ab}\cap\overline E\).
Conversely, take \(\alpha\in\widetilde E^{\ab}\cap\overline E\).
It is separable over \(\widetilde F\), since
\(\widetilde E/\widetilde F\) is finite separable. It follows that
\(\alpha\) is separable over \(F\), and thus over \(E\). Set
\(A=E(\alpha)\), and let \(N/E\) be its Galois closure.
By \eqref{eq:pseudofinite-relative-degree}, the minimal polynomial of
\(\alpha\) over \(E\) is also its minimal polynomial over
\(\widetilde E\). Since \(\widetilde E(\alpha)/\widetilde E\) is abelian,
that polynomial splits over \(\widetilde E(\alpha)\). Since \(N\) is
generated over \(E\) by its roots, we have
\[
 \widetilde F N=\widetilde E(\alpha).
\]
Applying \eqref{eq:pseudofinite-relative-degree} to \(N/E\) and \(A/E\)
gives \([N:E]=[A:E]\), and thus \(N=A\).
By \eqref{eq:pseudofinite-relative-galois}, \(A/E\) is abelian.
This proves \(E^{\ab}=\widetilde E^{\ab}\cap\overline E\).
Intersecting \eqref{eq:pseudofinite-enlarged-ab} with \(\overline E\) and
using \(E_s^{\ab}=\LL_{q_s}(E_s)\) from
Theorem~\ref{thm:langgeneration}, we immediately obtain
\eqref{eq:pseudofinite-general-ab}.

For part (iii), \(\kk_p\subseteq K\subseteq E\), and thus
Theorem~\ref{thm:langgeneration} immediately implies that \(E^{\ab}=\LL_p(E)\).

\end{proof}


\begin{thebibliography}{99}

\bibitem{Ax}
J.~Ax,
\emph{The elementary theory of finite fields},
Annals of Mathematics (2) \textbf{88} (1968), no.~2, 239--271.
\href{https://doi.org/10.2307/1970573}{doi:10.2307/1970573}.


\bibitem{BellSlomson}
J.~L. Bell and A.~B. Slomson,
\emph{Models and Ultraproducts: An Introduction},
Dover Publications, Mineola, NY, 2006.

\bibitem{Chatzidakis}
Z.~Chatzidakis,
\emph{Notes on the model theory of finite and pseudo-finite fields},
lecture notes, 2018.
\url{https://www.math.ens.psl.eu/~zchatzid/papiers/Singapore.pdf}.

\bibitem{Goss}
D.~Goss,
\emph{Basic Structures of Function Field Arithmetic},
Ergebnisse der Mathematik und ihrer Grenzgebiete (3), vol.~35,
Springer-Verlag, Berlin, 1996.
\href{https://doi.org/10.1007/978-3-642-61480-4}{doi:10.1007/978-3-642-61480-4}.

\bibitem{Hayes}
D.~R. Hayes,
\emph{Explicit class field theory for rational function fields},
Trans. Amer. Math. Soc. \textbf{189} (1974), 77--91.
\href{https://doi.org/10.1090/S0002-9947-1974-0330106-6}{doi:10.1090/S0002-9947-1974-0330106-6}.

\bibitem{Lang}
S.~Lang,
\emph{Unramified class field theory over function fields in several variables},
Annals of Mathematics (2) \textbf{64} (1956), no.~2, 285--325.
\href{https://doi.org/10.2307/1969975}{doi:10.2307/1969975}.

\bibitem{LangAlgebra}
S.~Lang,
\emph{Algebra}, revised third edition,
Graduate Texts in Mathematics, vol.~211,
Springer-Verlag, New York, 2002.
\href{https://doi.org/10.1007/978-1-4613-0041-0}{doi:10.1007/978-1-4613-0041-0}.

\bibitem{Milne}
J.~S. Milne,
\emph{Algebraic Groups: The Theory of Group Schemes of Finite Type over a Field},
Cambridge Studies in Advanced Mathematics, vol.~170,
Cambridge University Press, 2017.


\bibitem{Nguyen}
D.~Q.~N.~Nguyen,
\emph{Ultra-Galois theory and an analogue of the Kronecker--Weber theorem
for rational function fields over ultra-finite fields},
arXiv:2408.02158v1 (2024).
\url{https://arxiv.org/abs/2408.02158v1}.

\bibitem{Rosen}
M.~Rosen,
\emph{Number Theory in Function Fields},
Graduate Texts in Mathematics, vol.~210,
Springer-Verlag, New York, 2002.
\href{https://doi.org/10.1007/978-1-4757-6046-0}{doi:10.1007/978-1-4757-6046-0}.

\bibitem{Serre}
J.-P.~Serre,
\emph{Groupes alg\'ebriques et corps de classes},
Hermann, Paris, 1959.

\bibitem{Suwa}
N.~Suwa,
\emph{Group algebras and normal basis problem},
Tohoku Mathematical Journal (2) \textbf{67} (2015), no.~4, 495--505.
\url{https://www.jstage.jst.go.jp/article/tmj/67/4/67_495/_pdf}.

\bibitem{Thakur}
D.~S. Thakur,
\emph{Function Field Arithmetic},
World Scientific, River Edge, NJ, 2004.

\end{thebibliography}
\end{document}